\documentclass[11pt]{article}
\usepackage{amsmath,amsmath,amsthm,amssymb}
\usepackage{courier}
\usepackage{graphicx}
\usepackage{esint}
\usepackage{enumerate}
\usepackage{fullpage}
\usepackage{hyperref}
\usepackage{color}

\newtheorem{theorem}{Theorem}
\newtheorem*{thm}{Theorem}
\newtheorem{lemma}{Lemma}

\newtheorem{proposition}{Proposition}
\newtheorem{remark}{Remark}        

\numberwithin{equation}{section}

\begin{document}

\title{Hardy-Sobolev type inequalities and supercritical problems}

\author{John Villavert\footnote{email: john.villavert@gmail.com, john.villavert@utrgv.edu} \\
[0.2cm] {\small University of Texas, Rio Grande Valley}\\
{\small Edinburg, TX 78539, USA}
}

\date{}

\maketitle

\begin{abstract} 
The purpose of this article is to examine variants of classical elliptic problems that incorporate radial weights in both the elliptic operator and the coefficients of the nonlinear lower-order term involving a power non-linearity with strongly supercritical variable exponents. Using a variational approach, we derive Hardy-Sobolev-type inequalities and obtain existence results for the Dirichlet problem to this class of elliptic problems in the unit ball. Complimentary non-existence  results in both ball domains and the whole space are further established.
\end{abstract}

 \medskip


\section{Introduction and Main Results}\label{Introduction}
The aim of this paper is to study a class of elliptic equations of the form
\begin{equation}\label{initial equation}
-div(a(x)\nabla u) = b(x)u^{p(x)} ~\mbox{ in } \Omega \subset \mathbb{R}^N,
\end{equation}
where  $N \geq 3$, the domain $\Omega$ is either the whole space $\mathbb{R}^N$ or $B$, the open unit ball centered at the origin. Typically, the coefficients $a(x)$ and $b(x)$ are chosen to be radially symmetric weights, and the power nonlinearity $p(x)$ is variable and a perturbation of the critical exponent perturbed by yet another radial weight. 

Upon first glance, it may appear the focus here only stems from an interest in just deriving existence results for model equations but with the typical constant data replaced by variable ones. But our actual motivation for generating the results presented in this article is two-fold. First, we aim to establish weighted embeddings and inequalities involving variable exponents and weights that are radially symmetric, while on the other hand, generate existence (and nonexistence) results for equations of the form \eqref{initial equation}. These equations are naturally connected to sharp weighted inequalities and embeddings of the Sobolev and Hardy-Sobolev types, and particular cases are associated with some classical and fundamental problems arising in mathematics and the physical sciences. Indeed, this can already be seen in the constant exponent case, i.e., $p(x) \equiv p \in (0,+\infty)$ with radial coefficients (see \eqref{ckn equation}), as the equation essentially recovers the Euler-Lagrange equations for some Hardy-Sobolev and Caffarelli-Kohn-Nirenberg interpolation inequalities (see equation \eqref{ckn equation}).

On the other hand, another reason for our interest in equations of the form \eqref{initial equation} is because such model equations typically give rise to new obstacles and technical issues beyond their classical counterparts that involve only constant data for $a,b$ and $p$. That is, the methods that proved successful in the classical scenarios may break down and often require modifications or perhaps new approaches are needed. To further highlight our main study here in connection with the classical cases, let us review some relevant past results. First, however, we pause for a bit of background and introduce terminology. For a domain $\Omega \subseteq \mathbb{R}^N$, if $p\geq 1$ and $b > -N$, let $L^{p}_{b}(\Omega)$ be the usual weighted Lebesgue space of measurable functions $f$ on $\Omega$ such that the norm $\|f\|_{L^{p}_{b}(\Omega)}$ is finite, where
$$ \| f \|_{L^{p}_{b}(\Omega)}^{p} := \int_{\Omega} |f(x)|^p |x|^b \,dx.$$
Let $H^{1,a}_{0}(\Omega)$ be the first-order weighted Sobolev spaces, which can be viewed as the closure of the space $C^{\infty}_{c}(\Omega)$ of compactly supported smooth functions $f$ on $\Omega$ with respect to the norm $\|f\|_{H^{1,a}_{0}(\Omega)} = \|\nabla f\|_{L^{2}_{a}(\Omega)}$. For $\Omega = B$, we denote by $H^{1,a}_{0,rad}(B)$ the subspace of radially symmetric functions in the unit ball belonging to $H^{1,a}_{0}(B)$.

Now, we recall the sharp Hardy-Sobolev interpolation inequalities (see \cite{CKN84,CW01,ChouChu93,Talenti76,JiabaoWang11,GuoGuanWan16}) and other related results. The following summarizes the continuous embedding $H^{1,a}_{0}(\mathbb{R}^N) \hookrightarrow L^{2^{\ast}}_{b}(\mathbb{R}^N)$ and its related compact embeddings.

\begin{thm}\label{HS inequalities}
Let $N \geq 3$ and $\min\{ b, a - 2 \} > -N$. There exists a best constant $\mathcal{S} = \mathcal{S}_{N,a, b}$, depending only on $N, a$ and $b$, such that for each $u \in C_{c}^{1}(\mathbb{R}^N)$,
\begin{equation}\label{CKN}
\mathcal{S} \Big( \int_{\mathbb{R}^N} {|x|^{b}|u|^p } \,dx \Big)^{2/p} \leq \int_{\mathbb{R}^N} |x|^{a} |\nabla u|^2 \,dx,
\end{equation}
where
\begin{equation}\label{critical cond}
p = 2^{\ast}_{N,a,b} := \frac{2(N+b)}{N-2+a} \geq 2 ~ \mbox{ and }  a - 2 \leq \frac{2b}{p} \leq a.
\end{equation}
Moreover, $H^{1,a}_{0}(B) \hookrightarrow L^{p}_{b}(B)$ is compact for each $1\leq p < 2^{\ast}_{N,a,b}$, and $H^{1,a}_{0,rad}(B) \hookrightarrow L^{p}_{b}(B\backslash B_{\rho})$ with $0 < \rho < 1$ is compact for all $p \geq 1$.
\end{thm}

Note that for $a = 0$, the resulting endpoint cases of the inequalities in \eqref{critical cond} recover the classical sharp Sobolev and Hardy inequalities. And in the Sobolev case $a = b= 0$ with $\Omega = \mathbb{R}^N$, the resulting Euler-Lagrange equation is essentially given by the well-known scalar elliptic equation,
\begin{equation}\label{lane emden}
 -\Delta u = |u|^{p-2}u ~\mbox{ in } \Omega,
 \end{equation}
under the critical exponent $p=2^{\ast}_{N,0,0} = 2N/(N-2)$. More generally, the Euler-Lagrange equation for the sharp inequality in the previous theorem is given by
\begin{equation}\label{ckn equation}
 -div(|x|^a \nabla u) = |x|^{b}|u|^{p-2}u ~\mbox{ in } \Omega \backslash \{0\},
 \end{equation}
where  $\Omega = \mathbb{R}^N$. Prior to us describing the known existence and related results for equations \eqref{lane emden} and \eqref{ckn equation}, we pause to clarify the notions of solution we refer to hereafter. By a weak solution (or just  simply a solution) $u$ of \eqref{ckn equation} with either $\Omega = B$ or $\mathbb{R}^N$, we mean a function $u \in H^{1,a}_{0,loc}(\Omega) \cap L^{\infty}_{loc}(\Omega)$ satisfying the equation in the usual distribution sense. From elliptic regularity theory, such solutions of \eqref{ckn equation} (particularly of equation \eqref{lane emden}) are at least of class $C^{2}(\Omega \backslash\{0\})$ (respectively, $C^{2}(\Omega)$ in the special case of \eqref{lane emden}) satisfying the equation pointwise everywhere in $\Omega \backslash\{0\}$ (respectively, $\Omega$). In addition, if $u$ is of class $C^{2}(\Omega\backslash \{0\}) \cap C(\overline{\Omega})$, then we shall call the solution $u$ a regular solution of \eqref{ckn equation}.
 
 Equation \eqref{lane emden} is quite classical and is commonly referred to in the literature by either the Lane-Emden equation or the prescribing scalar curvature equation. Particularly, the solvability for positive classical solutions is completely classified. That is, positive solutions exist if and only if $p \geq 2^{\ast}_{N,0,0}$ and the following classification of solutions hold: every non-negative solution is trivial whenever $p < 2^{\ast}_{N,0,0}$ \cite{GS81}; and in the critical case $ p = 2^{\ast}_{N,0,0}$, every positive solution is radially symmetric and decreasing about some point, i.e., every positive solution $u$ of \eqref{lane emden} admits the form
\begin{equation*}
u(x) = (N(N-2))^{\frac{N-2}{4}} \Big( \frac{\epsilon}{ \epsilon^2 + |x - x_0|^{2} } \Big)^{\frac{N-2}{2}}, 
 \end{equation*}
 for some point $x_0 \in \mathbb{R}^N$ and some $\epsilon > 0$. The latter was first established in \cite{GNN81} for solutions exhibiting the fast decay $u(x) = O(|x|^{2-N})$ (see \cite{Obata71} for an equivalent result) then the decay assumption was later dropped in \cite{CGS89}. The proofs of both classification results in the critical and subcritical cases were markedly simplified in \cite{CL91} thanks to the method of moving planes enhanced by the Kelvin transform (see also \cite{YYLiZhu95} for analogous results using the method of moving spheres). Far more results have been established for the Lane-Emden equations in terms of its various types of solution, and it is perhaps difficult to properly reference the complete literature here in any reasonable manner. Therefore, we refer the readers to the monograph of Souplet and Quittner \cite{QS07} and the references therein for a comprehensive treatment of relevant results. However, we highlight a couple examples below to emphasize how the Lane-Emden equation and its variants are essential in a number of notable problems. For instance, these equations provide astrophysical models for the steady-state dynamics of rotating stellar structures \cite{Henon73} (see also \cite{Chandrasekhar57}). The classification of solutions in the subcritical case $p < 2^{\ast}_{N,0,0}$ combined with rescaling and blowup arguments lead to universal a priori estimates to a general class of elliptic boundary value problems \cite{GS81,PQS07}. And the classification of solutions in the critical case $p = 2^{\ast}_{N,0,0}$ is crucial to finding the best constant in the Sobolev inequality and in the resolution of the renowned Yamabe problem \cite{Yamabe60,Trudinger68,Aubin1976,Schoen1984} (see \cite{LeeParker87} for a nice survey). 
 
 For bounded, star-shaped domains, say $\Omega = B$ for the sake of simplicity, the optimal solvability of \eqref{lane emden} is well-known. Particularly, equation \eqref{lane emden} with $\Omega = B$ admits positive classical solutions if and only if $p < 2^{\ast}_{N,0,0}$, where the non-existence in the non-subcritical range can be deduced from the classical Pohozaev identity \cite{Pohozaev65}. 
 
 The results on the classification of solutions were extended to \eqref{ckn equation} in \cite{DuGuo13,GuoWan17}, and additional results on the radially symmetric, regular solutions were obtained by the author in \cite{Villavert:20}. Further and related studies on equation \eqref{ckn equation} can be found in \cite{DDG11,DuGuo15,GuoHuangDong20,Villavert:24,Villavert:25}).

  In \cite{ORufUbilla16}, among many other things, the authors considered a kind of supercritical Lane-Emden equation with variable exponent, 
 \begin{equation}\label{strongly supercritical le}
 -\Delta u = |u|^{2^{\ast}_{N,0,0} - 2+r^{\alpha}}u ~\mbox{ in } B,
 \end{equation}
 where $r = |x|$ and $\alpha > 0$ is in some suitable range. The authors implemented a variational approach in the spirit of Brezis-Nirenberg \cite{BN83} to establish continuous Sobolev-type embeddings and obtain the existence of positive solutions to \eqref{strongly supercritical le}. This equation can be interpreted to possess a strongly supercritical (albeit variable) exponent for $r>0$, which is somewhat surprising due to the non-existence result for the supercritical case but under constant exponents. That earlier work has inspired us to examine the solvability of the more general equation of \eqref{initial equation} to allow for variable exponents, especially as our recent results in \cite{Villavert:20,Villavert:24,Villavert:25} mirror those for the Lane-Emden equation but for equations like \eqref{ckn equation}. Hence, this has partly motivated our study in this paper to examine the boundary-value problem,
\begin{equation}\label{bvp}
  \left\{\begin{array}{r@{\;=\;}l@{\quad}l}
         -div(|x|^a \nabla u) & |x|^b |u|^{p(r)-2}u & \text{ in } \Omega \backslash \{0\}, \\
 	  u & 0 & \text{ on }\partial \Omega. \\
        \end{array}
 \right.
\end{equation}
 In this paper, the domain is either taken to be the unit ball $\Omega = B$ or whole space $\Omega = \mathbb{R}^N$, $p(r) = p + q(r)$, where the constant $p \geq 2^{\ast}$ is often taken to be critical, $p = 2^{\ast}_{N,a,b}$, and the mapping $q:[0,+\infty) \longrightarrow [0,+\infty)$ is of class $C([0,+\infty)) \cap C^{1}( (0,+\infty))$ and is strictly increasing in $(0,+\infty)$. Note the boundary condition is dropped in \eqref{bvp} if $\Omega = \mathbb{R}^N$.
\medskip

Throughout this paper, we shall impose the assumptions of Theorem \ref{HS inequalities} among other conditions for the parameters. Specifically, we always assume $N \geq 3$, 
\begin{equation}\label{parameters}
2^{\ast}_{N,a,b} \geq 2, ~ N-2+a > 0, ~ \mbox{ and } (N+b)/N \geq 2+b - a > 0,
\end{equation}
so that \eqref{critical cond} holds. We emphasize some of these conditions are indeed necessary; for example, the assumptions of \eqref{parameters} are necessary for the existence of certain solutions (see, for instance, \cite{GuoWan17} and \cite{Villavert:20} and the references therein for further details). And since it appears throughout the paper, for convenience we denote by $\theta$ the quantity 
\begin{equation}\label{theta}
\theta := \frac{2}{2+b-a} > 0.
\end{equation}
Moreover, we define $B_{R}$ to be the open ball in $\mathbb{R}^N$ of radius $R>0$ centered at the origin, $r = |x|$, and we always write $B$ for $B_1$. Then, if either $\Omega = B_R$ or $\Omega = \mathbb{R}^N$, $L^{p(r)}_{b}(\Omega)$ is the variable exponent weighted Lebesgue space of measurable functions $f:\Omega \longrightarrow \mathbb{R}$ such that $\int_{\Omega} |f(x)|^{p(r)} r^{b} \,dx < +\infty$, equipped with the norm
$$ \|f\|_{L^{p(r)}_{b}(\Omega)} = \inf \Big\{ \lambda > 0 \, \Big | \, \int_{\Omega} | f(x)/\lambda|^{p(r)} r^b \,dx \leq 1\Big \}.$$
Indeed, if $p(r) = p \geq 1$ is constant and then $b = 0$, these are just the classical weighted and unweighted Lebesgue spaces $L^{p}_{b}(\Omega)$ and $L^{p}(\Omega)$. We often denote positive universal constants in various estimates and inequalities below by $c$, $C$, $C_1,$ etc., which may change from line to line if repeated. When we feel it is necessary, we sometimes write $C(a,b,c,\ldots)$ in place of $C$ to indicate said constant's dependence on the parameters $a,b,c,\ldots,$ etc.

Hereafter, we shall exclusively focus on the variable radial exponent $p(r) = p + q(r)$, where $p \geq 1$ (and is often taken to equal $2^{\ast}_{N,a,b}$) and the mapping $q:[0,+\infty) \longrightarrow [0,+\infty)$ is as described above and further satisfies the subsequent local integrability bounds: there exists $0 < \ell \leq L$ such that
\begin{equation}\label{function q}
\ell t^{N+ \alpha + b}|\log t|^{\beta} \leq \|q\|_{L^{1}_{b}(B_t)} \leq L t^{N+b+\alpha}|\log t |^{\beta}~\mbox{ for small } t>0,
\end{equation}
where $0\leq \beta \leq 1$ and 
\begin{equation}\label{alpha}
 0 < \alpha < \min\Big\{ \frac{N+b}{2},\, N-2+a \Big\}.
\end{equation}
Model examples of $q(r)$ in the above framework include $q(r) = r^{\alpha}$, which was closely examined in the first work of \cite{ORufUbilla16} among other things. As we shall see, \eqref{function q}-\eqref{alpha} ensure the validity of the variational methods used in the paper, which we adopt and refine the ideas of \cite{ORufUbilla16} based off of \cite{BN83} (see \cite{Struwe96} for a survey of the classical ideas used here, and for more recent extensions of the aforementioned paper, please see \cite{deOliveiradoOJoaoUbilla19,deOliveiradoOJoaoUbilla19a,AraujoCerdaFariaSIlvaUbilla25}). 

Our first main result is a type of Hardy-Sobolev embedding with variable exponents. The first main result is the following theorem.
\begin{theorem}\label{theorem1}
If $\Omega = B$, $p(r) = p + q(r)$ satisfies \eqref{function q}-\eqref{alpha}, and  $p= 2^{\ast}_{N,a,b}$, then $S_{\alpha}(B) < +\infty$, where
\begin{equation}\label{variational problem}
S_{\alpha}(\Omega):= \sup \Big\{ \int_{\Omega} |f(x)|^{p(r)} r^{b} \,dx \, \Big | \, f \in H^{1,a}_{0,rad}(\Omega), \, \| \nabla f\|_{L^{2}_{a}(\Omega)} = 1 \Big\}.
\end{equation}
Thus, there holds the continuous embedding $H^{1,a}_{0,rad}(\Omega) \hookrightarrow L^{p(r)}_{b}(\Omega)$. In fact, for $p < 2^{\ast}_{N,a,b}$, this continuous radial embedding remains true and is compact.

\end{theorem}

Evidently, the supremum in \eqref{variational problem} is attained, and this is our next main result.

\begin{theorem}\label{theorem2}
Let $\Omega = B$ and suppose $p(r) = 2^{\ast}_{N,a,b} + q(r)$ satisfies \eqref{function q}-\eqref{alpha}. Then there exists an optimizer $u \in H^{1,a}_{0,rad}(\Omega)$ with $\| \nabla u\|_{L^{2}_{a}(\Omega)} = 1$ such that 
$$S_{\alpha}(\Omega) = \int_{\Omega} |u(x)|^{p(r)} r^{b} \,dx.$$ 
\end{theorem}
The proof of Theorem \ref{theorem2} will follow from the key fact that an extremal to the variational problem for $S_{\alpha}(B)$ exists so long as its `energy level' does not exceed a certain threshold explicitly given by the value $S_{0}(B)$ (see Theorem \ref{key thm} below), where
\begin{equation}\label{lambda0}
S_{0}(B):= \sup \Big\{ \int_{B} |f(x)|^{2^{\ast}_{N,a,b}} r^{b} \,dx \, \Big | \, f \in H^{1,a}_{0,rad}(B), \, \| \nabla f\|_{L^{2}_{a}(B)} = 1 \Big\}.
\end{equation}
This phenomenon in which a threshold for the energy level ensuring some sort of variational compactness holds is not at all surprising. Theorem \ref{theorem2} can be understood as regaining local compactness below some critical energy threshold, which resembles the renowned work of Brezis-Nirenberg \cite{BN83}, the aforementioned Yamabe problem and the more recent results in \cite{ORufUbilla16}. Note that sharp Hardy-Sobolev inequality \eqref{CKN} ensures $S_{0}(B)$ is finite, and the energy level for local compactness in the variational problem can be expressed in terms of the best constant from the Hardy-Sobolev inequality, i.e., $S_{0}(B) = \mathcal{S}^{-\frac{N+b}{N-2+a}}$.

Using variational methods with the help of Theorem \ref{theorem1}, we establish an existence result for problem \eqref{bvp}. In particular, we examine the $C^1$ functional $I_{\alpha}: H_{0,rad}^{1,a}(\Omega) \longrightarrow \mathbb{R}$ defined by
\begin{equation}\label{I_alpha}
I_{\alpha}(u) = \frac{1}{2} \int_{\Omega} |\nabla u|^2 \, |x|^a dx - \int_{\Omega} \frac{1}{2^{\ast}_{N,a,b} + q(r)} u^{2^{\ast}_{N,a,b} + q(r)} |x|^b \,dx
\end{equation}
and obtain positive radially symmetric solutions of \eqref{bvp} by searching for critical points to this energy functional. More precisely, we shall establish the following result.

\begin{theorem}\label{theorem3}
Let $\Omega = B$ and suppose $p(r) = 2^{\ast}_{N,a,b} + q(r)$ satisfies \eqref{function q}-\eqref{alpha}. Then the boundary-value problem \eqref{bvp} admits a positive solution in $H^{1,a}_{0,rad}(B)$.
\end{theorem}

Interestingly, thanks to a Pohozaev-type identity, the solution obtained in the preceding theorem must be, in a sense, large somewhere. That is, we show every radially symmetric solution $u$ of \eqref{bvp} in $\Omega = B$ such that  $0 \leq u \leq 1$ must be trivial (see Proposition \ref{pohozaev} and Theorem \ref{nonexistence theorem}). From this non-existence result for ``small" radial solutions on ball domains, we can simply adapt a shooting method to achieve a complementary existence result in the case of the whole space. Note that, as a result of this shooting method approach, the solution obtained in the following theorem is radially symmetric about the origin, strictly decreasing, and vanishes near $+\infty$.

\begin{theorem}\label{theorem4}\label{global existence}
Let $\Omega = \mathbb{R}^N$ and suppose $p \geq 2^{\ast}_{N,a,b}$ and $p(r) = p + q(r)$ satisfies \eqref{function q}-\eqref{alpha}. Then the equation
\begin{equation}\label{entire problem}
  \left\{\begin{array}{rl@{\quad}l}
         div(|x|^a \nabla u) + |x|^b |u|^{p(r) - 2}u = 0 & \text{ in } \mathbb{R}^N \backslash\{0\}, \\
 	  0 < u \leq 1 & \text{ in } \mathbb{R}^N, \\
        \end{array}
 \right.
\end{equation}
admits a radially symmetric, regular solution $u(r)$ such that $u \longrightarrow 0$ uniformly as $r \longrightarrow +\infty$.
\end{theorem}

The remaining parts of this paper are organized in the following manner. In the next section, we develop preliminary and intermediate results required in the proofs of the main results. Section \ref{main inequality section} gives the proofs of Theorems \ref{theorem1} and \ref{theorem2}, and Section \ref{existence pde section} contains the proofs of Theorem \ref{theorem3} and Theorem \ref{global existence}.

\section{Background and the sharp inequality}
This section recalls some key facts and establishes several intermediate results required to derive the main results. We start with a version of the so-called radial lemma.
\begin{lemma}\label{radial lemma}
For any $u \in H^{1,a}_{0,rad}(B)$, 
\begin{equation}\label{radial lemma id1}
|u(x)|^2 \leq \frac{1}{(N-2+a)\omega_N} \frac{\|\nabla u\|^{2}_{L^{2}_{a}(B)}}{r^{N-2+a}}.
\end{equation}
\end{lemma}

\begin{proof}
Choose any $u \in H^{1,a}_{0,rad}(B)$. Then \eqref{radial lemma id1} follows easily from the estimates,
\begin{align*}
|u(r)| = {} & \Big| \int_{r}^{1} u'(s) \,ds \leq \int_{r}^{1} \Big | u'(s) s^{(N-1+a)/2} \frac{1}{s^{(N-1+a)/2 }}\Big | \,ds \\
\leq {} & \Big(\int_{0}^{1} \omega_N |u'(s)|^2 s^{N-1+a} \,ds \Big)^{1/2} \Big( \omega_{N}^{-1} \int_{r}^{1} s^{-(N-1+a)} \,ds \Big)^{1/2} \\
= {} & \Big( \frac{1}{(N-2+a)\omega_N} \Big)^{1/2} \Big(\frac{1}{r^{N-2+a} }- 1 \Big)^{1/2} \|\nabla u\|_{L^{2}_{a}(B)}\\
\leq {} & \Big( \frac{1}{(N-2+a)\omega_N} \Big)^{1/2} \Big(\frac{1}{r^{N-2+a} } \Big)^{1/2} \|\nabla u\|_{L^{2}_{a}(B)}.
\end{align*}
\end{proof}
Next, let us recall some facts regarding the best constant in the Hardy-Sobolev inequality and the associated extremal functions in the proper settings, including some related results we require in the later sections. Firstly, the best constant of this sharp inequality can be characterized by the variational problem
$$ \mathcal{S} = \mathcal{S}_{N,a,b} = \inf_{u \in M} \frac{ \|\nabla u\|^{2}_{L^{2}_{a}(\mathbb{R}^N)} }{\|u\|^{2}_{L^{2^{\ast}_{N,a,b}}_{b}(\mathbb{R}^N)} } , $$
where the infimum is taken over $M$, the collection of non-trivial, radially symmetric functions $u  \in L^{2^{\ast}_{N,a,b}}_{b}(\mathbb{R}^N)$ with $\nabla u \in L^{2}_{a}(\mathbb{R}^N)$. Observe that
\begin{equation}
S_{0}(B) = S_{0}(\mathbb{R}^N) = \mathcal{S}^{-\frac{N+b}{N-2+a}}.
\end{equation}
Now, in the range $a - 2 \leq b/2^{\ast}_{N,a,b} < a$, the best constant is achieved by extremals that are constant multiples of the one-parameter family of bubble functions 
\begin{equation}\label{bubble functions}
 v^{\ast}_{\epsilon}(r) = [(N+b)(N-2+a)]^{\frac{N-2+a}{2(2+b-a)}} \Big( \frac{\epsilon}{ \epsilon^2 + r^{2+b-a} } \Big)^{\frac{N-2+a}{2+b-a}} ~ \mbox{ for any } \epsilon > 0, 
 \end{equation}
which, up to a multiplicative constant, are positive, radially symmetric solutions of
$$ -div(|x|^a \nabla u) = |x|^b u^{2^{\ast}_{N,a,b} - 1} ~ \mbox{ in } \mathbb{R}^N \backslash \{0\}.$$
This family of bubble functions also satisfies
\begin{equation}\label{bubble energy}
 \| \nabla v^{\ast}_{\epsilon}\|^{2}_{L^{2}_{a}(\mathbb{R}^N)}  = \|v^{\ast}_{\epsilon}\|^{2^{\ast}_{N,a,b}}_{ L^{2^{\ast}_{N,a,b} }_{b}(\mathbb{R}^N)} = \mathcal{S}^{\frac{N+b}{2+b-a}}.
 \end{equation}
 \begin{remark}
 Although the functions given in \eqref{bubble functions} are locally bounded, they are at best of class $C^{2}(\mathbb{R}^N \backslash \{0\} ) \cap C(\mathbb{R}^N)$ due to the general range of values for $a$ and $b$ (of course unless, for example, we take $a = b =0$, in which case the bubble functions are classical $C^{2}(\mathbb{R}^N)$ solutions). This observation motivates  our notion of regular solution defined earlier. 
 \end{remark}
Pick a proper cut-off function $\eta = \eta_\rho \in C^{\infty}_{c}(\Omega)$ with $0 \leq \eta \leq 1$ and $\eta_{\rho} \equiv 1$ in a suitable neighborhood $B_{\rho} \subset \Omega$, where we will usually suppress the subscript $\rho > 0$ and just write $\eta$ for convenience. Defining $v_{\epsilon} = \eta v^{\ast}_{\epsilon}$, then $\{v_{\epsilon}\}$ and $\{v_{\epsilon}^{\ast}\}$ shall serve key roles later, e.g., these serve as proper test functions for estimating $S_{\alpha}(B)$. To do so requires the following facts on their asymptotic properties.

\begin{lemma}\label{asymptotic}
For all suitably small $\epsilon > 0$, 
\begin{enumerate}[(1)]
\item $\displaystyle \int_{B} |\nabla v_{\epsilon}|^2 |x|^a \,dx = \mathcal{S}^{\frac{N+b}{2+b-a}} + O(\epsilon^{\theta(N-2 + a) })$,
\item $\displaystyle \int_{B} |v_{\epsilon}|^{2^{\ast}_{N,a,b}} |x|^b \,dx = \mathcal{S}^{\frac{N+b}{2+b-a}} + O(\epsilon^{\theta (N+b) })$,
\item $0 \leq \displaystyle\int_{0}^{\epsilon^{\theta} } \Big( \frac{1}{2^{\ast}_{N,a,b} } - \frac{1}{p(r) } \Big) v_{\epsilon}(r)^{2^{\ast}_{N,a,b}} r^{N-1+b} \,dr  \leq  (2^{\ast}_{N,a,b})^{-2}  \epsilon^{-\theta(N+b) } \|q\|_{L^{1}_{b}(B_{\epsilon^{\theta}} )}$;
\item there exists $c>0$, independent of $\epsilon$, such that
$$I(\epsilon) := \displaystyle \int_{0}^{\epsilon^{\theta } }  v^{\ast}_{\epsilon}(r)^{2^{\ast}_{N,a,b}} \Big( v^{\ast}_{\epsilon}(r)^{q(r)}  - 1\Big) r^{N-1+b} \,dr \geq c | \log \epsilon | \epsilon^{-\theta(N+b) } \|q\|_{L^{1}_{b}(B_{\epsilon^{\theta}} )};$$
\item $v^{\ast}_{\epsilon}(r) \geq 1$ if and only if $0\leq r \leq \delta$, where 
\begin{equation}\label{choice delta}
\delta = \delta(N,a,b,\epsilon) := [\epsilon ( \sqrt{(N+b)(N-2+a)} - \epsilon)]^{\frac{1}{2+b-a}}.
\end{equation}

\end{enumerate}
\end{lemma}
\begin{proof}
We first establish parts $(1)$ and $(2)$. Let $\eta = \eta_\rho$ and define $v_{\epsilon} = \eta v^{\ast}_{\epsilon}$ as above. Then we get
\begin{align*}
\int_{B} |\nabla v_{\epsilon}|^2 |x|^a \,dx = {} & \int_{B} |\nabla v^{\ast}_{\epsilon}|^2 \eta^2 |x|^a \,dx + O(\epsilon^{\frac{2(N-2 + a)}{2+b-a} }) \\
= {} & \int_{\mathbb{R}^N} |\nabla v^{\ast}_{\epsilon}|^2 |x|^a \,dx + O(\epsilon^{\frac{2(N-2 + a)}{2+b-a} } ) 
\end{align*}
and
\begin{equation*}
\int_{B} |v_{\epsilon}|^{2^{\ast}_{N,a,b}} |x|^b \,dx = \int_{\mathbb{R}^N} |v^{\ast}_{\epsilon}|^{2^{\ast}_{N,a,b}} |x|^b \,dx + O(\epsilon^{\frac{2(N+b)}{2+b-a}}). 
\end{equation*}
Properties $(1)$ and $(2)$ then follow from \eqref{bubble energy} while noting \eqref{theta}. Part (3) follows from the estimate
\begin{align*}
0 \leq {} &\int_{0}^{\epsilon^{\frac{2}{2+b-a} } } \Big( \frac{1}{2^{\ast}_{N,a,b} } - \frac{1}{2^{\ast}_{N,a,b} + q(r) } \Big) v_{\epsilon}(r)^{2^{\ast}_{N,a,b}} r^{N-1+b} \,dr \\
\leq {} & (2^{\ast}_{N,a,b})^{-2} \int_{0}^{\epsilon^{\frac{2}{2+b-a} } } q(r)\epsilon^{-\frac{2(N+b)}{2+b-a}} r^{N-1+b } \,dr.
\end{align*}
The deduction of part (5) is straightforward. So, we are left to establish the lower bound estimate for $I(\epsilon)$. To this end, we shall need the following claim. There exist constants $C_1$ and $C_2$ with $0 < C_1 \leq C_2$ such that for all sufficiently small $\epsilon > 0$, 
\begin{equation}\label{int claim}
C_1 q(r)\log v^{\ast}_{\epsilon}(r) \leq v_{\epsilon}^{\ast}(r)^{q(r)} - 1 = e^{q(r)\log v^{\ast}_{\epsilon}(r)} - 1 \leq C_2 q(r)\log v^{\ast}_{\epsilon}(r) \mbox{ for all } 0 < r < \delta.
\end{equation}
If we denote $C_{N,a,b} = ( (N+b)(N-2+a))^{ \frac{N-2+a}{2(2+b-a)}}$, then $\log C_{N,a,b} > 0$ because \eqref{parameters} implies $C_{N,a,b} > 1$. From part (5), $v_{\epsilon}^{\ast} \geq 1$ in $B_{\delta}$ and due to the properties of $q(r)$, this gives us
\begin{equation*}
0 \leq q(r) \log v_{\epsilon}^{\ast}(r) \leq q(\delta) \log ( C_{N,a,b} \epsilon^{-\frac{N-2+a}{2+b-a}} ) \leq c_1 q(\delta) + c_2 q(\delta) |\log \epsilon |.
\end{equation*}
So, in view of $q(\delta) \approx q(\epsilon^{\frac{1}{2+b-a}}) = O( \epsilon^{\alpha \theta /2} |\log \epsilon |^{\beta})$ and thanks to \eqref{function q}, for all $ 0 \leq r < \delta$ we get
\begin{equation}\label{size}
0 \leq q(r) \log v_{\epsilon}^{\ast}(r) \leq c_{1}\epsilon^{\alpha\theta/2}|\log \epsilon|^{\beta} + c_{2} \epsilon^{\alpha \theta/2}|\log \epsilon|^{1 + \beta} = o(1)
\end{equation}
for some positive constants $c_1$ and $c_2$. Then, by the mean-value theorem, for sufficiently small $\epsilon$, there exists some point $\xi$ between $0$ and $q(r) \log v_{\epsilon}^{\ast}(r)$ such that
$$ 0 \leq e^{q(r) \log v_{\epsilon}^{\ast}(r) } - 1= e^{\xi} q(r) \log v_{\epsilon}^{\ast}(r) ~\mbox{ for all } 0 \leq r < \delta.$$
From \eqref{size} and uniform continuity, there exist positive constants $C_1$ and $C_2$ such that for all small $\epsilon > 0$, $C_1 \leq e^{\xi} \leq C_2$, and we deduce the desired claim. From this claim and since $\epsilon^{\theta} < \delta$ for small enough $\epsilon > 0$, it follows further that
\begin{align*}
\int_{0}^{\epsilon^{\theta } } {} &  v^{\ast}_{\epsilon}(r)^{2^{\ast}_{N,a,b}} \Big( v^{\ast}_{\epsilon}(r)^{q(r)}  - 1\Big) r^{N-1+b} \,dr\\
\geq {} & C_1 \int_{0}^{\epsilon^{\frac{2}{2+b-a} } } {C_{N,a,b}}^{2^{\ast}_{N,a,b}} ( 2\epsilon )^{-\frac{2(N+b)}{2+b-a}}( q(r) \log {C_{N,a,b}}( \frac{\epsilon}{\epsilon^2 + r^{2+b-a} })^{\frac{N-2+a}{2+b-a}}  ) r^{N+b} \,\frac{dr}{r} \\
\geq {} & c \frac{ \log C_{N,a,b} + \frac{N-2+a}{2+b-a} \log (2\epsilon )^{-1} }{ \epsilon^{ \frac{2(N+b)}{2+b-a} }} \int_{0}^{\epsilon^{\frac{2}{2+b-a} } } q(r) r^{N-1+b} \,dr \\
\geq {} & c \frac{ \frac{N-2+a}{2+b-a} | \log (\epsilon ) | }{ \epsilon^{ \frac{2(N+b)}{2+b-a} }}\int_{0}^{\epsilon^{\frac{2}{2+b-a} } } q(r) r^{N-1+b} \,dr \\
\geq {} & c | \log \epsilon | \epsilon^{-\theta(N+b) }\int_{0}^{\epsilon^{\theta } } q(r) r^{N-1+b} \,dr,
\end{align*}
where we again used the fact that $\log C_{N,a,b} > 0$. This completes the proof of the lemma.

\end{proof}

\begin{lemma}\label{lemma energy threshold}
As $\epsilon \longrightarrow 0$, the sequence $v_{\epsilon} \rightharpoonup 0$ in $H_{0,rad}^{1,a}(B)$ and 
\begin{equation}
 I_{\alpha}(v_{\epsilon}) \longrightarrow \frac{2+b-a}{2(N+b)}\mathcal{S}^{\frac{N+b}{2+b-a}},
 \end{equation}
 where $I_{\alpha}$ was defined in \eqref{I_alpha}.
 \end{lemma}
 
 \begin{proof}
 The weak convergence of the sequence of bubble functions to the trivial function is standard. The last assertion follows from the fact that, as $\epsilon \longrightarrow 0$, 
 \begin{align*}
  \int_{B} \frac{1}{2^{\ast}_{N,a,b} + q(r)} v_{\epsilon}^{2^{\ast}_{N,a,b} + q(r) } |x|^b \,dx = {} & \frac{1}{2^{\ast}_{N,a,b} } \int_{B}  v_{\epsilon}^{2^{\ast}_{N,a,b} } |x|^b \,dx \\
 {} & ~\,~\,~ + \int_{B}  v_{\epsilon}^{2^{\ast}_{N,a,b} } \Big( \frac{v_{\epsilon}^{q(r) } }{2^{\ast}_{N,a,b} + q(r) } - \frac{1}{2^{\ast}_{N,a,b} }  \Big) |x|^b \,dx \\
= {} & \frac{1}{2^{\ast}_{N,a,b}} \mathcal{S}^{\frac{N+b}{2+b-a}} + O(\epsilon^{\frac{(N+b)\theta}{2} } ) + O(\epsilon^{\theta \alpha} | \log \epsilon |^{1+\beta}).
\end{align*}
 To see why the above asymptotic expansion holds, note from part (5) of Lemma \ref{asymptotic}, we can find a unique $0 < \delta < 1$ depending only on $\epsilon, N, a$ and $b$ (see \eqref{choice delta}), such that $v^{\ast}_{\epsilon}(r) \leq 1$ in $[\delta,1]$ and $v^{\ast}_{\epsilon}(r) > 1$
in $[0,\delta)$. 
Now, split the integral as follows
 \begin{align*}
 \int_{0}^{1} v_{\epsilon}(r)^{2^{\ast}_{N,a,b} }  {} & \Big( \frac{v_{\epsilon}(r)^{q(r)} }{2^{\ast}_{N,a,b} + q(r) } - \frac{1}{2^{\ast}_{N,a,b} }  \Big) r^{N-1+b} \,dr = J_1 + J_2 \\
 := {} &  \int_{\delta}^{1} + \int_{0}^{\delta} v_{\epsilon}(r)^{2^{\ast}_{N,a,b} } \Big( \frac{v_{\epsilon}(r)^{q(r) } }{2^{\ast}_{N,a,b} + q(r) } - \frac{1}{2^{\ast}_{N,a,b} }  \Big) r^{N-1+b} \,dr.
 \end{align*}
We estimate the first term $J_1$ by noting that
 \begin{align*}
\int_{\delta}^{1} \, v_{\epsilon}(r)^{2^{\ast}_{N,a,b}}  \Big| \frac{v_{\epsilon}(r)^{q(r) } }{2^{\ast}_{N,a,b} + q(r) } - {} & \frac{1}{2^{\ast}_{N,a,b} }  \Big| r^{N-1+b} \,dr \\
\leq {} & C\int_{\delta}^{1}  v_{\epsilon}(r)^{2^{\ast}_{N,a,b}}   ( 1 - v_{\epsilon}(r)^{q(r) }  ) r^{N-1+b} \,dr \\
\leq {} & C\int_{\delta}^{1} \, v^{\ast}_{\epsilon}(r)^{2^{\ast}_{N,a,b} } r^{N-1+b} \,dr  \\
\leq {} & C \int_{\delta}^{1} \frac{ \epsilon^{\frac{2(N+b)}{2+b-a} } }{r^{2(N+b)} } r^{N-1+b} \,dr  \\
\leq {} &  C \epsilon^{\frac{2(N+b)}{2+b-a} } \int_{\delta}^{1} r^{-(N+1+b)} \,dr  \\
\leq {} & C (N+b)^{-1} \epsilon^{\frac{2(N+b)}{2+b-a} } ( \delta^{-(N+b)} - 1^{-(N+b)}).
\end{align*}
Since $\delta \geq c\epsilon^{\frac{1}{2+b-a}}$, we get
\begin{equation*}
 |J_1 | \leq C_1 \epsilon^{\frac{2(N+b)}{2+b-a}}\delta^{-(N+b)} \leq C_1 \epsilon^{ \frac{N+b}{2+b-a} }.
  \end{equation*}
For the second term, we can take $\epsilon$ small enough so that $\eta \equiv 1$ in $B_{\delta}$ and so
 \begin{align*}
 |J_2| \leq {} & C  \int_{0}^{\delta} v_{\epsilon}(r)^{2^{\ast}_{N,a,b} } \Big| \frac{ v_{\epsilon}(r)^{ q(r) } }{ 2^{\ast}_{N,a,b} + q(r) } - \frac{1}{2^{\ast}_{N,a,b}} \Big | r^{N-1+b} \,dr \\
 \leq {} & C \int_{0}^{\delta} v_{\epsilon}^{\ast}(r)^{2^{\ast}_{N,a,b} } \Big( e^{q(r) \log v_{\epsilon}^{\ast}(r) } - 1 \Big) r^{N-1+b} \,dr \\
  \leq {} & C \epsilon^{-\frac{2(N+b)}{2+b-a}} \int_{0}^{\delta} C_2 q(r) \log v_{\epsilon}^{\ast}(r) r^{N-1+b} \,dr \leq C \epsilon^{-\theta(N+b)}|\log\epsilon| \int_{0}^{\epsilon^{\theta}} q(r)r^{N-1+b} \,dr,
 \end{align*}
where we applied \eqref{int claim} once again. In view of \eqref{function q}, we have
\begin{equation}\label{q energy}
\|q\|_{L^{1}_{b}(B_{\epsilon^{\theta}})} \leq C\epsilon^{\theta(N+b+\alpha)}|\log \epsilon|^{\beta}
\end{equation}
so that $|J_2| \leq C \|q\|_{L^{1}_{b}(B_{\epsilon^{\theta}})} \epsilon^{-\frac{2(N+b)}{2+b-a}}|\log\epsilon |  = O(\epsilon^{\theta \alpha} | \log \epsilon |^{1+\beta})$. Hence, combining the above estimates for $J_1$ and $J_2$ yields $|J_1| + |J_2| = o(1)$ as $\epsilon \longrightarrow 0$ and the proof is complete.
\end{proof}

In characterizing the best constant $S_{\alpha}(B)$, we may consider the free energy functional $E_{\alpha} :  H^{1,a}_{0,rad}(B) \longrightarrow \mathbb{R}$, where
\begin{equation}\label{E functional}
E_{\alpha}(f) = \int_{B}\Big( \frac{  |f| }{ \| \nabla f \|_{L^{2}_{a}(B)} } \Big )^{2^{\ast}_{N,a,b} + q(r) } |x|^b \,dx ~ \mbox{ for } f \in H^{1,a}_{0,rad}(B),
\end{equation}
and Theorem \ref{theorem1} ensures $S_{\alpha}(B) = \sup \Big\{ E_{\alpha}(u) \, |\, u \in H^{1,a}_{0,rad}(B) \backslash \{0\} \Big\} = sup_{u \in M} E_{\alpha}(u) < +\infty$, where $M = \{ u \in H^{1,a}_{0,rad}(B) \, | \, \| \nabla u \|_{L^{2}_{a}(B) } = 1 \} $. If $p(r) = p = 2^{\ast}_{N,a,b}$, we can take $\alpha = 0$ and define $E_0$ by
\begin{equation*}
E_{0}(f) = \int_{B}\Big( \frac{  |f| }{ \| \nabla f \|_{L^{2}_{a}(B)} } \Big )^{2^{\ast}_{N,a,b} } |x|^b \,dx ~ \mbox{ for } f \in H^{1,a}_{0,rad}(B).
\end{equation*}
Now, in verifying the best constant $S_{\alpha}(B)$ is attained, we need to establish some properties for normalized maximizing sequences. By a (normalized) maximizing sequence $\{u_n\}$ for $S_{\alpha}(B)$, we mean a maximizing sequence $u_n \in H^{1,a}_{0,rad}(B)$ with $\|\nabla u_n \|_{L^{2}_{a}(B)} = 1$ such that $E_{\alpha}(u_n) \longrightarrow S_{\alpha}(B)$ as $n \longrightarrow +\infty$. Our first two lemmas compile some results on bounded sequences in $H^{1,a}_{0,rad}(B)$, the first of which is just a variant of the Brezis-Lieb lemma, so we state it here without proof, as well as some other related convergence results.

\begin{lemma}\label{BL}
Let $\{u_n\}$ be a bounded sequence in $H^{1,a}_{0,rad}(B)$. Then, up to subsequences, $u_n \rightharpoonup u$ in $H^{1,a}_{0,rad}(B)$ for some $u \in H^{1,a}_{0,rad}(B)$, and there hold
\begin{equation}\label{BL1}
\int_{B} |u_{n}|^{2^{\ast}_{N,a,b} + q(r) } |x|^{b} \,dx = \int_{B} |u_{n} - u|^{2^{\ast}_{N,a,b} + q(r) } |x|^{b} \,dx + \int_{B} |u|^{2^{\ast}_{N,a,b} + q(r) } |x|^{b} \,dx + o(1)
\end{equation}
and
\begin{equation}\label{BL2}
\int_{B} |\nabla u_n |^2 |x|^{a} \,dx = \int_{B} |\nabla(u_{n} - u)|^2 |x|^{a} \,dx + \int_{B} |\nabla u |^2 |x|^{a} \,dx + o(1).
\end{equation}
\end{lemma}

\begin{lemma}\label{max sequence lemma}
Let $\{u_n\}$ be a maximizing sequence for $S_{\alpha}(B)$ with weak limit $u$. If $\|\nabla u\|_{L^{2}_{a}(B)} \in [0,1)$ and
\begin{equation}\label{energy level 1}
S_{\alpha}(B) > \mathcal{S}^{-\frac{N+b}{N-2+a}},
\end{equation} 
then
\begin{enumerate}[(a)]
\item the weak limit is trivial, i.e., $u = 0$;
\item for every $0 < \rho < 1$, 
\begin{equation}\label{msl2}
\lim_{n \rightarrow \infty} \int_{\rho}^{1} |u_{n}'(r)|^{2} r^{N-1+a} \,dr = 0.
\end{equation}
\end{enumerate}
\end{lemma}

\begin{proof}
We show the weak limit $u = 0$. To see why, we assume that $u \neq 0$ and $\|\nabla u\|_{L^{2}_{a}(B)} \in (0,1)$ such that \eqref{energy level 1} holds. Noting the definition of $S_{\alpha}(B)$ and using \eqref{BL1}-\eqref{BL2}, we have that
\begin{align*}
S_{\alpha}(B) = {} & \int_{B} u_{n}^{2^{\ast}_{N,a,b} + q(r) } |x|^{b} \,dx + o(1) \\
\leq {} &  \|\nabla(u_n - u) \|^{2^{\ast}_{N,a,b}}_{L^{2}_{a}(B)}  \int_{B} \Big(\frac{|u_{n} - u|}{ \|\nabla(u_n - u) \|_{L^{2}_{a}(B)} }  \Big)^{2^{\ast}_{N,a,b} + q(r) } |x|^{b} \,dx \\
{} & ~ ~ ~ ~ ~ + \| \nabla u \|^{2^{\ast}_{N,a,b}}_{L^{2}_{a}(B)}  \int_{B} \Big( \frac{u}{ \| \nabla u \|_{L^{2}_{a}(B)} } \Big)^{2^{\ast}_{N,a,b} + q(r) } |x|^{b} \,dx + o(1) \\
\leq {} & \|\nabla(u_n - u) \|^{2^{\ast}_{N,a,b}}_{L^{2}_{a}(B)} S_{\alpha}(B) +  \| \nabla u \|^{2^{\ast}_{N,a,b}}_{L^{2}_{a}(B)}  S_{\alpha}(B) + o(1) \\
=  {} & S_{\alpha}(B)\Big( (1- \| \nabla u \|^{2}_{L^{2}_{a}(B)} + o(1)  )^{2^{\ast}_{N,a,b}/2} + \|\nabla u \|_{L^{2}_{a}(B)}^{2^{\ast}_{N,a,b}} \Big)+ o(1) \\
< {} & S_{\alpha}(B).
\end{align*}
We reach a contradiction and therefore, $u_n \rightharpoonup u = 0$ in $H^{1,a}_{0,rad}(B)$. We further show that the sequence $\{ u_n \}$ satisfies, for any $0 < \rho < 1$,
$$ \int_{\rho}^{1} |u_{n}'(r)|^2 r^{N-1+a} \,dr \longrightarrow 0 ~ \mbox{ as }  n \longrightarrow +\infty.$$
Indeed, for any $p \geq 1$, the compactness of the radial embedding $H^{1,a}_{rad}(B \backslash B_{\rho}) \hookrightarrow L^{p}(B \backslash B_{\rho})$ implies
\begin{equation}\label{convergence stuff} 
\int_{\rho}^{1} |u_{n}(r)|^{2^{\ast}_{N,a,b} + q(r) } r^{N-1+b} \,dr = o(1) ~\mbox{ and } ~ \int_{\rho}^{1} |u_{n}(r)|^{2} r^{N-1+b} \,dr = o(1).
\end{equation}
Of course, standard variational arguments leads to 
$$\langle E_{\alpha}'(u_n), \phi \rangle = o(1) \text{ uniformly for } \phi  \text{ in bounded sets of } H^{1,a}_{0,rad}(B),$$
that is, 
$$ \int_{B} p(r) |u_n|^{p(r)} |x|^b \,dx \cdot \int_{B} \nabla u_n \cdot \nabla \phi |x|^a \,dx = \int_{B} p(r) |u_n |^{p(r) -2} u_n \phi |x|^b \,dx + o(1).$$
Define $\phi = \eta u_n$, where $0 \leq \eta \leq 1$ is a radial cut-off function in $C^{\infty}(B)$ with $\eta(r) = 0$ for $0\leq r < \rho/2$ and $\eta(r) = 1$ for $\rho \leq r \leq 1$. Then the previous identity reduces to 
\begin{align*}
o(1)
&=\int_{\rho/2}^{1}\eta(r)|u_n'(r)|^2r^{N-1+a}\,dr\\
&\quad+\int_{\rho/2}^{1}u_n(r)u_n'(r)\eta'(r)r^{N-1+a}\,dr+o(1)\\
&\geq\int_{\rho}^{1}|u_n'(r)|^2r^{N-1+a}\,dr+o(1),
\end{align*}
which leads to our desired claim.
\end{proof}

\begin{lemma}\label{BS lemma}
Let $\{u_n\}$ be a bounded sequence in $H^{1,a}_{0,rad}(B)$ satisfying \eqref{msl2}. Then, up to subsequences, $u_{n} \rightharpoonup u$ in $H^{1,a}_{0,rad}(B)$ for some function $u \in H^{1,a}_{0,rad}(B)$, and there exists a constant $C>0$ such that for each suitably small $\rho < 1/2$, 
\begin{align*}
\int_{B} {} & |u_{n}|^{2^{\ast}_{N,a,b} + q(r) } |x|^b \,dx \\
\leq {} & (1+ C q(\rho)|\log \rho| ) \int_{B} |u_{n}(r)|^{2^{\ast}_{N,a,b} } |x|^{b} \,dx + C|\log\rho| \Big( \int_{B\backslash B_{\rho} } |\nabla u_n|^2 |x|^a \,dx\Big)^{1/2}.
\end{align*}
\end{lemma}

\begin{proof}
Split the integral
\begin{align*}
\int_{B} |u_{n}|^{2^{\ast}_{N,a,b} + q(r)} |x|^b \,dx = {} & \omega_N \int_{0}^{1} |u_{n}(r)|^{2^{\ast}_{N,a,b} + q(r) } r^{N-1+b} \,dr \\
= {} &  \Big( \int_{0}^{\rho} + \int_{\rho}^{1} \Big) \omega_N |u_{n}(r)|^{2^{\ast}_{N,a,b} + q(r)} r^{N-1+b} \,dr \\
=: {} & I_{1} + I_{2}
\end{align*}
for sufficiently small $\rho> 0$. Then, thanks to Lemma \ref{radial lemma}, we estimate

\begin{align*}
I_{1} := {} & \omega_N \int_{0}^{\rho} |u_{n}(r)|^{2^{\ast}_{N,a,b} + q(r) } r^{N-1+b} \,dr \\
= {} & \omega_N \int_{0}^{\rho} |u_{n}(r)|^{2^{\ast}_{N,a,b} } r^{N-1+b} \,dr  +\omega_N \int_{0}^{\rho} |u_{n}(r)|^{2^{\ast}_{N,a,b} } \Big( |u_{n}(r)|^{q(r) } - 1 \Big) r^{N-1+b} \,dr \\
\leq {} & \omega_N \int_{0}^{\rho} |u_{n}(r)|^{2^{\ast}_{N,a,b} } r^{N-1+b} \,dr  \\
{} & ~ + \omega_N \int_{0}^{\rho} |u_{n}(r)|^{2^{\ast}_{N,a,b} } \Big( \Big(\frac{1}{\sqrt{N-2+a}} r^{-\frac{N-2+a}{2} } \Big)^{q(r) } - 1 \Big) r^{N-1+b} \,dr \\
\leq {} & \omega_N \int_{0}^{\rho} |u_{n}(r)|^{2^{\ast}_{N,a,b} } r^{N-1+b} \,dr\\
{} & + \omega_N \int_{0}^{\rho} |u_{n}(r)|^{2^{\ast}_{N,a,b} } \Big( e^{ q(r) ( -\log \sqrt{N-2+a} - \frac{N-2+a}{2}\log r ) }- 1 \Big) r^{N-1+b} \,dr \\
\leq {} & \omega_N \int_{0}^{\rho} |u_{n}(r)|^{2^{\ast}_{N,a,b} } r^{N-1+b} \,dr + \omega_N \int_{0}^{\rho} |u_{n}(r)|^{2^{\ast}_{N,a,b} } \Big( e^{Cq(r) |\log r |}- 1 \Big) r^{N-1+b} \,dr \\
\leq {} & \omega_N \int_{0}^{\rho} |u_{n}(r)|^{2^{\ast}_{N,a,b} } r^{N-1+b} \,dr + Cq(\rho) |\log \rho| \omega_N \int_{0}^{\rho} |u_{n}(r)|^{2^{\ast}_{N,a,b} } r^{N-1+b} \,dr.
\end{align*}
Using similar arguments in the proof of Lemma \ref{radial lemma}, we get for any $\rho \leq r \leq 1$, 
\begin{align*}
|u_{n}(r)| = {} &\Big | \int^{1}_{r} u_{n}'(s) \,ds \Big | = \Big | \int^{1}_{r} u_{n}'(s) s^{\frac{N-1+a}{2}}s^{-\frac{N-1+a}{2}} \,ds \Big | \\
\leq {} & \Big( \omega_N \int_{\rho}^{1} |u_{n}'(s)|^2 s^{N-1+a} \,ds \Big)^{1/2} \Big( \omega_{N}^{-1} \int_{r}^{1} s^{-(N-1 + a)} \,ds \Big)^{1/2} \\
\leq {} & C(r^{-(N-2+a)} - 1^{-(N-2+a)})^{1/2} \Big( \omega_N \int_{\rho}^{1} |u_{n}'(s)|^2 s^{N-1+a} \,ds \Big)^{1/2} \\
\leq {} & Cr^{-(N-2+a)/2} \Big( \omega_N \int_{\rho}^{1} |u_{n}'(s)|^2 s^{N-1+a} \,ds \Big)^{1/2}.
\end{align*}
Then, from $ \int_{\rho}^{1} |u_{n}'(s)|^2 s^{N-1+a} \,ds = o(1)$, we deduce
\begin{align*}
I_{2} \leq {} & C \omega_N \int_{\rho}^{1} |u_{n}(r)|^{2^{\ast}_{N,a,b}+ q(r) } r^{N-1+b} \,dr \\
\leq {} & C  \int_{\rho}^{1} r^{-(N-2+a)(2^{\ast}_{N,a,b} + q(r) )/2} r^{N-1+b} \Big( \omega_N \int_{\rho}^{1} |u_{n}'(s)|^2 s^{N-1+a} \,ds \Big)^{(2^{\ast}_{N,a,b}+q(r) )/2}  \,dr \\
\leq {} & C \Big( \int_{\rho}^{1} r^{-(N-2+a) 2^{\ast}_{N,a,b} /2 } r^{N-1+b} \,dr\Big) \Big( \omega_N \int_{\rho}^{1} |u_{n}'(s)|^2 s^{N-1+a} \,ds \Big)^{1/2}  \\
\leq {} & C \Big( \int_{\rho}^{1} r^{- 1} \,dr\Big) \Big( \omega_N \int_{\rho}^{1} |u_{n}'(s)|^2 s^{N-1+a} \,ds \Big)^{1/2}
\end{align*}
thus completing the proof of the lemma.
\end{proof}

The next result is a Pohozaev-type identity for radial solutions of problem \eqref{bvp}.

\begin{proposition}\label{pohozaev}
Fix any $R>0$ and recall that $q \in C^{1}((0,R]))$ with $q'(r) > 0$ in $(0,R]$. For a given $u_0 > 0$, let $p + 1 \geq 2^{\ast}_{N,a,b}$ and suppose $u \in C^{2}((0,R)) \cap C([0,R])$ satisfies the problem
\begin{equation}\label{ODE}
\left\{ \begin{array}{cc}
 u''(r) + ( \frac{N-1 + a}{r} ) u'(r) + r^{b-a}u(r)^{p+ q(r)} = 0, ~ u(r) > 0, ~ r > 0, \medskip \\
   u'(r) = o(r^{-(N-1+a)}) ~ \mbox{ near } ~ r = 0, \medskip \\
  u(R) = 0, ~ u(0) = u_0.
\end{array}\right.
\end{equation}
Then 
\begin{align*}
\Big(\frac{N+b}{p+1} - \frac{N-2+a}{2} \Big) \int_{0}^{R} {} &  u(r)^{p+1 +q(r)} r^{N-1+b}\,dr \\
= {} &  \frac{R^{N+a}}{2}u'(R)^2 - \frac{1}{p+1} \int_{0}^{R} q(r) u(r)^{p+ q(r)} u'(r) r^{N+b} \,dr \\
{} & ~\,~\,~ - \frac{1}{p+1} \int_{0}^{R} q'(r)u(r)^{p+1+q(r)}\log u(r) r^{N+b} \,dr.
\end{align*}
\end{proposition}

 \begin{proof}
 Multiplying the ODE in \eqref{ODE} by $u'(r)r^{N+a}$ then integrating from $0$ to $R$ will lead to 
 \begin{align*}
  -\int_{0}^{R} u'(r)u''(r) r^{N+a} \,dr - (N-1+a) \int_{0}^{R} {} & u'(r)^2 r^{N-1+a} \,dr \\
  = {} & \int_{0}^{R} \Big( \frac{u(r)^{p+1}}{p+1}\Big)' \exp(q(r) \log u(r)) r^{N+b} \,dr.
  \end{align*}
 Noting that our assumptions in \eqref{ODE} ensure $r^{N+a}u'(r)^2 = o(1)$ near $r = 0$. Therefore, an integration by parts on the first term of the left-hand side of the preceding identity reveals
 \begin{align}\label{pohozaev1}
  -\frac{R^{N+a}}{2}u'(R)^2 - \frac{N-2+a}{2} \int_{0}^{R} {} & u'(r)^2 r^{N-1+a} \,dr \notag \\
  = {} & \int_{0}^{R} \Big( \frac{u(r)^{p+1}}{p+1}\Big)' \exp( q(r) \log u(r)) r^{N+b} \,dr.
  \end{align}
Since 
\begin{align*}
(u(r)^{q(r)} {} &  r^{N+b})' =( \exp(q(r) \log u(r) r^{N+b})' \\
= {} &(N+b)u(r)^{q(r)} r^{N-1+b} + q(r) u(r)^{q(r) - 1} u'(r)r^{N+b} + q'(r) u(r)^{q(r)} \log u(r) r^{N+b},
\end{align*}
integration by parts once again shows that the right-hand side of \eqref{pohozaev1} becomes
\begin{align}\label{pohozaev2}
\int_{0}^{R} {} & \Big( \frac{u(r)^{p+1}}{p+1}\Big)' \exp(q(r)\log u(r)) r^{N+b} \,dr = -\frac{N+b}{p+1} \int_{0}^{R} u(r)^{p+q(r)+1} r^{N-1+b} \,dr \\
- {} & \frac{1}{p+1} \int_{0}^{R} q(r) u(r)^{p+ q(r)} u'(r) r^{N+b} \,dr - \frac{1}{p+1} \int_{0}^{R} q'(r)u(r)^{p+1+ q(r)}\log u(r) r^{N+b} \,dr.\notag
\end{align}
Similarly, multiplying the ODE in \eqref{ODE} by $u(r)r^{N-1+a}$ and integrating from $0$ to $R$ leads to 
\begin{equation}\label{pohozaev3}
\int_{0}^{R} u'(r)^2 r^{N-1+a} \,dr = \int_{0}^{R} u(r)^{p+1+ q(r)} r^{N-1+b} \,dr.
\end{equation}
Hence, we deduce the desired identity after applying \eqref{pohozaev2} and \eqref{pohozaev3} to \eqref{pohozaev1} and rearranging terms accordingly.
 \end{proof}

\begin{remark}
For any radially symmetric $u(|x|) = u(r) \in C^{2}(B_{R}\backslash \{0\})$, a simple check will verify
$$div(|x|^a \nabla u) = r^{a}\Big( u''(r) + ( \frac{N-1 + a}{r} ) u'(r)  \Big).$$ 
Hence, if $0 < R \leq +\infty$ and $u(r) \in C^{2}((0,R)) \cap C([0,R))$ satisfies \eqref{ODE}, then $u= u(|x|)$ also defines a radially symmetric, regular solution of \eqref{bvp} in $\Omega = B_{R}$ (of course it should be understood that $\Omega = \mathbb{R}^N$ if $R = +\infty$).
\end{remark}

The following is a consequence of Proposition \ref{pohozaev} and will be key to our proof of Theorem \ref{theorem4}.
\begin{theorem}\label{nonexistence theorem}
Let $p \geq 2^{\ast}_{N,a,b}$ and suppose $u \in C^{2}(B\backslash\{0\} )\cap C(B)$ is a radially symmetric solution of problem \eqref{bvp} such that $0 \leq u \leq 1$. Then $u \equiv 0$ in $\overline{B}$.
\end{theorem}

\begin{remark}
From Proposition \ref{pohozaev}, this result applies more generally to $\Omega = B_R$, the open ball of radius $R>0$ centered at the origin. We shall prove it in this context, since we will further apply this more general version to derive Theorem \ref{global existence} and get the existence of entire solutions by combining Theorem \ref{nonexistence theorem} with a basic shooting method.
\end{remark}
\begin{proof}[Proof of Theorem \ref{nonexistence theorem}]
Suppose $0 \leq u \leq 1$ is a radially symmetric solution of \eqref{bvp} in $\Omega = B_R$. On the contrary, if $u \not\equiv 0$, then we deduce that $u > 0$ in $\Omega$ by the strong maximum principle. Then, by the monotonicity of $u(r)$ and $q(r)$ (since $q' \geq 0$), the fact
$$\frac{N+b}{p+1} - \frac{N-2+a}{2} \leq 0$$
whenever  $p \geq 2^{\ast}_{N,a,b}$, and since $u \leq 1$ implies $\int_{0}^{R} q'(r) u(r)^{p+1+q(r)}\log u(r)r^{N+b}\,dr \leq 0$, we invoke the Pohozaev-type identity from Proposition \ref{pohozaev} to reach the contradiction
\begin{align*}
0 \geq {} & \Big(\frac{N+b}{p+1} - \frac{N-2+a}{2} \Big) \int_{0}^{R} u(r)^{p+1 + q(r)} r^{N-1+b}\,dr = \frac{R^{N+a}}{2}u'(R)^2 \\
- {} &\frac{1}{p+1} \int_{0}^{R} q(r) u(r)^{p+q(r)} u'(r) r^{N+b} \,dr - \frac{1}{p+1} \int_{0}^{R} q'(r) u(r)^{p+1+q(r)}\log u(r) r^{N + b} \,dr \\
{} & > 0.
\end{align*}
Hence, we conclude that $u \equiv 0$ in $\overline{\Omega}$.

\end{proof}

\section{Proofs of the main sharp inequalities}\label{main inequality section}
We are now prepared to prove the main results.
\begin{proof}[Proof of Theorem \ref{theorem1}]
Choosing any $u \in H^{1,a}_{0,rad}(B)$ with $\| \nabla u\|_{L^{2}_{a}(B)} = 1$, we see that
$$ \int_{B} |u|^{2^{\ast}_{N,a,b} + q(r) } |x|^b \,dx = \Big( \int_{0}^{R_1} + \int_{R_1}^{1}\Big) |u(r)|^{2^{\ast}_{N,a,b} + q(r) } r^{N-1+b} \,dr := I_1 + I_2,$$
for suitably small $0 < R_1 < 1$ to be specified below. Firstly, we estimate $I_1$. Invoking Lemma \ref{radial lemma} and because \eqref{function q} implies $q(r) \leq Cr^{\alpha}|\log r|^{\beta} = o(1)$ near $r = 0$ and thus
$$ exp\Big(\frac{N-2+a}{2} q(r) \log (1/r)\Big) \leq C\frac{N-2+a}{2} q(r) \log (1/r) + 1 ~\mbox{ for small }~ r > 0,$$
we get
\begin{align*}
I_1 = {} &  \int_{0}^{R_1} |u(r)|^{2^{\ast}_{N,a,b} } r^{N-1+b} \,dr  + \int_{0}^{R_1} |u(r)|^{2^{\ast}_{N,a,b} } ( u(r)^{ q(r)} - 1)  r^{N-1+b} \,dr  \\
\leq {} & S_{0}(B) + \int_{0}^{R_1} |u(r)|^{2^{\ast}_{N,a,b} } ( u(r)^{q(r)} - 1)  r^{N-1+b} \,dr \\
\leq {} & S_{0}(B) + C\int_{0}^{R_1} \Big( \frac{1}{r^{\frac{N-2+a}{2}} } \Big)^{\frac{2(N+b)}{N-2+a}}  \Big[ \Big( \frac{1}{r^{\frac{N-2+a}{2}} } \Big)^{q(r)} - 1 \Big] r^{N-1+b} \,dr\\
\leq {} & S_{0}(B) + C\int_{0}^{R_1} q(r) \log(1/r) \,\frac{dr}{r} \\
\leq {} & S_{0}(B) + C\int_{0}^{R_1} r^{\alpha} |\log r|^{1+\beta} \,\frac{dr}{r}  \leq C < +\infty.
\end{align*}
Likewise, estimating $I_2$ leads to
\begin{align*}
I_2 = {} &  \int_{R_1}^{1} |u(r)|^{2^{\ast}_{N,a,b} + q(r) } r^{N-1+b} \,dr \leq \int_{R_1}^1 \Big( \frac{1}{r^{\frac{N-2+a}{2}} } \Big)^{2^{\ast}_{N,a,b} + q(r) } r^{N-1+b} \,dr \\
\leq {} & \int_{R_1}^{1}  \frac{1}{r^{\frac{N-2+a}{2} q(r)  } } \,\frac{dr}{r} 
\leq \int _{R_1}^{1}  \exp\Big( \frac{N-2+a}{2}q(r)| \log r | \Big) \,\frac{dr}{r} < +\infty.
\end{align*}
Observe that the continuous embedding and the argument above remains true for $p < 2^{\ast}_{N,a,b}$. To show the compactness of the embedding, suppose $\{ v_n \}$ be a bounded sequence in $H^{1,a}_{0,rad}(B)$ and let $p < 2^{\ast}_{N,a,b}$. By the compact embedding of $H^{1,a}_{0,rad}(B) \hookrightarrow L^{p}_{b}(B)$ (for details, see for instance \cite{CW01,JiabaoWang11,GuoGuanWan16,GuoGuanWanGuan17}), there is some $v \in H^{1,a}_{0,rad}(B)$ such that up to subsequences, $v_n \rightharpoonup v$ and $v_n \longrightarrow v$ in $L^{p}_{b}(B)$. Setting $u_n = v_n - v$, the proof concludes once we verify $\int_{0}^{1} |u_{n}(r)|^{p +q(r) } r^{N-1+b} \,dr \longrightarrow 0$. Let us verify that the latter assertion is true. As in the proof of Lemma \ref{max sequence lemma}, for a small enough fixed $\rho$ with $0 < 2\rho< 1$, our sequence also satisfies \eqref{convergence stuff}. Then, similar to our estimate of $I_1$ earlier, we can deduce
\begin{align*}
 \int_{0}^{\rho} |u_{n}(r)|^{p + q(r) } r^{N-1+b} \,dr  \leq {} &  \int_{0}^{\rho} |u_{n}(r)|^{p} r^{N-1+b} \,dr  \\
 {} & ~\,~\,~\,~ + \int_{0}^{\rho} |u_{n}(r)|^{p} ( |u_{n}(r)|^{ q(r) } - 1)  r^{N-1+b} \,dr \\
 \leq {} & o(1) + C\int_{0}^{\rho} r^{\alpha + \gamma} |\log r|^{1+\beta} \,\frac{dr}{r}, 
 \end{align*}
 where $\gamma = N+b - p\frac{N-2+a}{2} > 0$. On the other hand, $\int_{\rho}^{1} |u_n|^{p+q(r) } r^{N-1+b} \,dr \longrightarrow 0$ by the standard compact embedding. Hence, we can choose $\rho$ sufficiently small to deduce the desired claim.
 \end{proof}

\begin{theorem}\label{key thm}
Let $\Omega = B$ and suppose that $p(r) = 2^{\ast}_{N,a,b} + q(r) $ satisfies \eqref{function q}-\eqref{alpha}. If $\mathcal{S}^{-\frac{N+b}{N-2+a}} < S_{\alpha}(\Omega) $, then the best constant $S_{\alpha}(\Omega)$ is achieved. 
\end{theorem}
\begin{proof}

Suppose \eqref{energy level 1} holds and let $\{u_n\}$ be a maximizing sequence for $S_{\alpha}(B)$. Since $E_{\alpha}(|f|) = E_{\alpha}(f)$ in \eqref{E functional}, we may assume each $u_n$ is non-negative and non-trivial in $B$. By Lemma \ref{max sequence lemma}, $u_n \rightharpoonup u$ for some $u \in H^{1,a}_{0,rad}(B)$ and the lower semi-continuity of norms ensure $\|\nabla u\|_{L^{2}_{a}(B)} \leq 1$. Now, if  $\|\nabla u\|_{L^{2}_{a}(B)} = 1$, then \eqref{BL2} of Lemma \ref{BL} implies that $\{u_n\}$ converges strongly to $u$ in $H^{1,a}_{0,rad}(B)$. Then $u$ is a maximizer for the best constant $S_{\alpha}(B)$ thereby completing the proof. Hence, it suffices to show $\|\nabla u\|_{L^{2}_{a}(B)} \neq 1$ cannot happen. 

So, assume on the contrary that $\|\nabla u\|_{L^{2}_{a}(B)} < 1$. By Lemma \ref{max sequence lemma}, we have that $u_n \rightharpoonup u = 0$. We will use this, Lemma \ref{BS lemma} and \eqref{msl2} of Lemma \ref{max sequence lemma} to deduce the claim:  
\begin{equation}\label{key claim}
S_{\alpha}(B) = \omega_N \int_{0}^{1} |u_{n}(r)|^{2^{\ast}_{N,a,b} + q(r) } r^{N-1+b} \,dr \leq S^{-\frac{N+b}{N-2+a}} + o(1),
\end{equation}
and we reach a contradiction with \eqref{energy level 1} thereby completing the proof of the theorem. Therefore, we just need to establish the last claim. Choosing an arbitrary $\epsilon > 0$, Lemma \ref{BS lemma} and the definition of $S_{0}(B)$ imply 
\begin{align*} 
\omega_N \int_{0}^{1} {} & |u_{n}(r)|^{2^{\ast}_{N,a,b} + q(r) } r^{N-1+b} \,dr \\
\leq {} & (1 + Cq(\rho)|\log \rho| ) \omega_N \int_{0}^{\rho} |u_{n}(r)|^{2^{\ast}_{N,a,b} } r^{N-1+b} \,dr \\
{} & ~\,~\,~\,~ + C|\log \rho| \Big( \omega_N \int_{\rho}^{1} |u_{n}'(s)|^2 s^{N-1+a} \,ds \Big)^{1/2}\\
\leq {} & S_{0}(B)(1 + Cq(\rho)|\log \rho| ) + C|\log \rho| \Big( \omega_N \int_{\rho}^{1} |u_{n}'(s)|^2 s^{N-1+a} \,ds \Big)^{1/2}.
\end{align*}
Due to \eqref{function q} and the Lebesgue differentiation theorem, $c\rho^{\alpha} |\log \rho|^{\beta} \leq q(\rho) \leq C\rho^{\alpha}|\log \rho|^{\beta}$ for small $\rho>0$. From Lemma \ref{max sequence lemma}, we can then pick $\rho$ small enough so that $Cq(\rho)|\log \rho| S_{0}(B) \leq \epsilon/2$ and take a positive integer $N_0$ such that $n \geq N_0$ implies $C|\log\rho|\Big( \omega_N \int_{\rho}^{1} |u_{n}'(s)|^2 s^{N-1+a} \,ds \Big)^{1/2} \leq \epsilon/2$. Thus, we get for each $\epsilon > 0$, there exists an integer $N_0 \geq 1$ such that $n \geq N_0$ implies
$$ \int_{B} |u_{n}|^{2^{\ast}_{N,a,b} + q(r) } |x|^b \,dx = \omega_N \int_{0}^{1} |u_{n}(r)|^{2^{\ast}_{N,a,b} + q(r) } r^{N-1+b} \,dr \leq \mathcal{S}_{0}(B) + \epsilon,$$
which leads to \eqref{key claim}. This finishes the proof of the theorem.
\end{proof}

We shall show that $S_{\alpha}(B)$ indeed exceeds the threshold indicated in Theorem \ref{key thm} and thus establishing the result of Theorem \ref{theorem2}.
\begin{theorem}\label{energy level theorem}
Let $\Omega = B$ and suppose $p(r) = 2^{\ast}_{N,a,b} + q(r)$ satisfies \eqref{function q}-\eqref{alpha}. Then $\mathcal{S}^{-\frac{N+b}{N-2+a}} < S_{\alpha}(\Omega) $. 
\end{theorem}

\begin{proof}

Define $\{ v_{\epsilon}\}$ as before and let $w_{\epsilon} = \lambda_{\epsilon}^{-1}v_{\epsilon}$ with $\lambda_{\epsilon} = \| \nabla v_{\epsilon}\|_{L^{2}_{a}(B)}$. Thus, $ \| \nabla w_{\epsilon}\|_{L^{2}_{a}(B)} = 1$ and Lemma \ref{asymptotic} give $\lambda^{2}_{\epsilon} = S^{\frac{N+b}{2+b-a}} + O(\epsilon^{\theta(N-2+a)})$. Then 
\begin{align}\label{asymptotic1}
 \int_{B}w_{\epsilon}^{2^{\ast}_{N,a,b} + q(r) } |x|^b \,dx = {} &  \omega_N \int_{0}^{1} \lambda_{\epsilon}^{-(2^{\ast}_{N,a,b} + q(r) )}  v_{\epsilon}(r)^{2^{\ast}_{N,a,b} + q(r) } r^{N-1+b}\,dr \notag \\
\geq {} &  \omega_N \int_{0}^{1} \frac{ (1+O(q(r)))v_{\epsilon}(r)^{2^{\ast}_{N,a,b} + q(r) } }{\Big[\mathcal{S}^{\frac{N+b}{2+b-a}} + O(\epsilon^{(N-2+a)\theta}) \Big]^{2^{\ast}_{N,a,b}/2} }r^{N-1+b} \,dr \notag \\
 \geq {} & \omega_N \int_{0}^{1}  \frac{v_{\epsilon}(r)^{2^{\ast}_{N,a,b} + q(r) } }{ \Big[  \mathcal{S}^{\frac{N+b}{2+b-a} }  \Big]^{ \frac{N+b}{N-2+a } } }r^{N-1+b} \,dr + O(\epsilon^{\alpha\theta} |\log \epsilon |^{\beta}).
 \end{align}
Lemma \ref{asymptotic} again yields
\begin{equation}\label{asymptotic2}
\frac{ \|v_{\epsilon}\|^{2^{\ast}_{N,a,b}}_{L^{2^{\ast}_{N,a,b}}_{b}(B)} }{  \Big[  \mathcal{S}^{\frac{N+b}{2+b-a} }  \Big]^{ \frac{N+b}{N-2+a } }  } = \frac{ \mathcal{S}^{\frac{N+b}{2+b-a} } + O(\epsilon^{\frac{2(N+b)}{2+b-a}}) }{  \Big[  \mathcal{S}^{\frac{N+b}{2+b-a} } \Big]^{ \frac{N+b}{N-2+a } }  } =  \mathcal{S}^{-\frac{N+b}{N-2+a}} + O(\epsilon^{(N+b)\theta } ).
\end{equation}
By the radial symmetry and monotonicity of the bubble functions, we rewrite the integral, 
$$ \int_{B} v_{\epsilon}(x)^{2^{\ast}_{N,a,b} + q(r) } |x|^b \,dx = \omega_N \Big( \int_{0}^{\delta} + \int_{\delta}^{1} \, v_{\epsilon}(r)^{2^{\ast}_{N,a,b} + q(r) } r^{N-1+b} \,dr \Big)$$
where $\omega_N = |\partial B_{1}|$, and from \eqref{choice delta} in Lemma \ref{asymptotic}, we can find a unique positive $\delta < 1$ such that $v^{\ast}_{\epsilon}(r) \leq 1$ in $[\delta,1]$ and $v^{\ast}_{\epsilon}(r) > 1$
in $[0,\delta)$.

To start, we estimate the second integral on the right-hand side, i.e., 
\begin{align}\label{estimating perturbed integral}
\int_{\delta}^{1} \, v_{\epsilon}(r)^{2^{\ast}_{N,a,b} + q(r) } {} & r^{N-1+b} \,dr \leq \int_{\delta}^{1} \, (\eta(r) v^{\ast}_{\epsilon}(r))^{2^{\ast}_{N,a,b} + q(r) } r^{N-1+b} \,dr \notag \\
\leq {} & \int_{\delta}^{1} \, v^{\ast}_{\epsilon}(r)^{2^{\ast}_{N,a,b} } r^{N-1+b} \,dr 
\leq C\int_{\delta}^{1} \frac{ \epsilon^{\frac{2(N+b)}{2+b-a} } }{r^{2(N+b)} } r^{N-1+b} \,dr \notag \\
\leq {} & C \epsilon^{\frac{2(N+b)}{2+b-a} } \int_{\delta}^{1} r^{-(N+1+b)} \,dr \notag \\
\leq {} & C(N+b)^{-1} \epsilon^{\frac{2(N+b)}{2+b-a} } ( \delta^{-(N+b)} - 1 ) 
\end{align}
Since \eqref{choice delta} implies $\delta > [\frac{1}{2}(N+b)(N-2+a)]^{\frac{1}{2(2+b-a)}} \,\epsilon^{\frac{1}{2+b-a} }$ provided that $\epsilon << \frac{1}{2}\sqrt{(N+b)(N-2+a)}$, we get 
$$ \int_{\delta}^{1} \, v_{\epsilon}(r)^{2^{\ast}_{N,a,b} + q(r) } r^{N-1+b} \,dr = O( \epsilon^{\frac{N+b}{2+b-a} } ).$$
Likewise, similar arguments also lead to
$$ \int_{\delta}^{1} \, v_{\epsilon}(r)^{2^{\ast}_{N,a,b} } r^{N-1+b} \,dr = O( \epsilon^{\frac{N+b}{2+b-a} } ).$$
If we set 
$$ A:= \int_{0}^{1} v_{\epsilon}(r)^{2^{\ast}_{N,a,b} + q(r) } r^{N-1+b} \,dr,$$
then
\begin{align*}
A = {} & \int_{0}^{1} v_{\epsilon}(r)^{2^{\ast}_{N,a,b} } r^{N-1+b} \,dr   + \int_{0}^{1} \Big( v_{\epsilon}(r)^{2^{\ast}_{N,a,b} + q(r) }  - v_{\epsilon}(r)^{2^{\ast}_{N,a,b} } \Big) r^{N-1+b} \,dr \\
= {} &\int_{0}^{1} v_{\epsilon}(r)^{2^{\ast}_{N,a,b} } r^{N-1+b} \,dr + O( \epsilon^{\frac{N+b}{2+b-a} } ) \\
{} & ~\,~\,~\,~ + \int_{0}^{\delta} \Big( v_{\epsilon}(r)^{2^{\ast}_{N,a,b} + q(r) }  - v_{\epsilon}(r)^{2^{\ast}_{N,a,b} } \Big) r^{N-1+b} \,dr \\
= {} & \int_{0}^{1} v_{\epsilon}(r)^{2^{\ast}_{N,a,b} } r^{N-1+b} \,dr + O( \epsilon^{\frac{N+b}{2+b-a} } ) \\
{} & ~\,~\,~\,~ + \int_{0}^{\delta} \Big( (\eta_{\rho}v^{\ast}_{\epsilon}(r))^{2^{\ast}_{N,a,b} + q(r) }  - (\eta_{\rho}v^{\ast}_{\epsilon}(r))^{2^{\ast}_{N,a,b} } \Big) r^{N-1+b} \,dr 
\end{align*}
Thus, 
\begin{align*}
A \geq {} & \int_{0}^{1} v_{\epsilon}(r)^{2^{\ast}_{N,a,b} } r^{N-1+b} \,dr + O( \epsilon^{\frac{N+b}{2+b-a} } ) \\
 {} & ~\,~\,~\,~ + \int_{0}^{\delta} \Big( v^{\ast}_{\epsilon}(r)^{2^{\ast}_{N,a,b} + q(r)}  - v^{\ast}_{\epsilon}(r)^{2^{\ast}_{N,a,b} } \Big) r^{N-1+b} \,dr \\
  \geq {} & \int_{0}^{1} v_{\epsilon}(r)^{2^{\ast}_{N,a,b} } r^{N-1+b} \,dr + O( \epsilon^{\frac{N+b}{2+b-a} } ) \\
{} & ~\,~\,~\,~ + \int_{0}^{ \epsilon^{\theta}} \Big( v^{\ast}_{\epsilon}(r)^{2^{\ast}_{N,a,b} + q(r)}  - v^{\ast}_{\epsilon}(r)^{2^{\ast}_{N,a,b} } \Big) r^{N-1+b} \,dr \\
 =  {} & \int_{0}^{1} v_{\epsilon}(r)^{2^{\ast}_{N,a,b} } r^{N-1+b} \,dr + I(\epsilon) + O( \epsilon^{\frac{N+b}{2+b-a} } ) \\
 \geq {} &  \int_{0}^{1} v_{\epsilon}(r)^{2^{\ast}_{N,a,b} } r^{N-1+b} \,dr + c|\log \epsilon | \epsilon^{-(N+b)\theta }\|q\|_{L^{1}_{b}(B_{\epsilon^{\theta}})} + O( \epsilon^{\frac{N+b}{2+b-a} } ).
\end{align*}
provided we take $\epsilon > 0$ sufficiently small with $\epsilon^{\theta} < \delta < \rho$ and apply part $(4)$ of Lemma \ref{asymptotic}. Hence, from this estimate, \eqref{function q}-\eqref{alpha} with $\|q\|_{L^{1}_{b}(B_{\epsilon^{\theta} } )}\geq c\epsilon^{\theta(N+b+\alpha) }$, and \eqref{asymptotic1}-\eqref{asymptotic2}, we get for all sufficiently small $\epsilon > 0$,
\begin{align*}
S_{\alpha}(B) \geq {} & \int_{B} w_{\epsilon}^{2^{\ast}_{N,a,b} + q(r) } |x|^b \,dx =  \int_{0}^{1}  \frac{v_{\epsilon}(r)^{2^{\ast}_{N,a,b} + q(r) } }{ \Big[  \mathcal{S}^{\frac{N+b}{2+b-a} }  \Big]^{ \frac{N+b}{N-2+a } } }r^{N-1+b} \,dr + O(\epsilon^{\alpha\theta} |\log \epsilon |^{\beta}) \\
\geq {} & \frac{ \|v_{\epsilon}^{\ast}\|^{2^{\ast}_{N,a,b}}_{L^{2^{\ast}_{N,a,b}}_{b}(B)} }{ \Big[  \mathcal{S}^{\frac{N+b}{2+b-a} }  \Big]^{ \frac{N+b}{N-2+a } } }  + O(\epsilon^{\alpha\theta} |\log \epsilon |^{\beta}) +  c| \log \epsilon |^{1+\beta} \epsilon^{\alpha \theta } + O(\epsilon^{\frac{N+b}{2+b-a}}) \\
\geq {} & \mathcal{S}^{-\frac{N+b}{N-2+a} } +  c \epsilon^{\alpha \theta } | \log \epsilon |^{1+\beta} + O(\epsilon^{\frac{N+b}{2} \theta} ) + O(\epsilon^{\alpha\theta} |\log \epsilon |^{\beta}) \\
> {} & \mathcal{S}^{-\frac{N+b}{N-2+a} }.
\end{align*}

\end{proof}
 
\begin{proof}[Proof of Theorem \ref{theorem2}]
The result follows from Theorem \ref{key thm} and Theorem \ref{energy level theorem}.
\end{proof}

\section{The existence of solutions to the weighted elliptic problem}\label{existence pde section}

Recall the $C^1$ functional $I_{\alpha}: H_{0,rad}^{1,a}(\Omega) \longrightarrow \mathbb{R}$ by
\begin{equation*}
I_{\alpha}(u) = \frac{1}{2} \int_{\Omega} |\nabla u|^2 \, |x|^a dx - \int_{\Omega} \frac{1}{2^{\ast}_{N,a,b} + q(r)} u^{2^{\ast}_{N,a,b} +q(r)} |x|^b \,dx.
\end{equation*}
Defining $v_{\epsilon} = \eta v^{\ast}_{\epsilon}$ with a suitable cut-off function $\eta$ as before, then we have the following.

It is also straightforward to check $\{ v_{\epsilon} \}_{\epsilon > 0}$ is indeed a Palais-Smale (PS) sequence.  Moreover, Lemma \ref{lemma energy threshold} shows that this sequence does not converge strongly, and the value $\frac{2+b-a}{2(N+b)}\mathcal{S}^{\frac{N+b}{2+b-a}}$ is a critical level for non-compactness. That is, we shall further verify that if the energy level instead lies below this critical threshold, we recover the compactness. Let us define
\begin{equation}\label{c}
c = \inf_{g \in \Gamma} \sup_{t \in [0,T]} I_{\alpha}(g(t)),
\end{equation}
where $\Gamma = \{ \varphi \in C([0,T]; H^{1,a}_{0, rad}(B) ) \, | \, \varphi(0) = 0 \mbox{ and } \varphi(T) = T v_{\epsilon} \}$. First, we assert the following.
\begin{proposition}\label{subenergy level prop}
There holds
\begin{equation}\label{subenergy level}
c < \frac{2+b-a}{2(N+b)}\mathcal{S}^{\frac{N+b}{2+b-a}}.
\end{equation}
\end{proposition}
As a consequence, this allows us to extract a $(PS)_c$ sequence whose limit yields a desired solution of \eqref{bvp}. To establish \eqref{subenergy level}, note $\Gamma$ is non-empty, since $g(\tau) = \tau v_{\epsilon} \in \Gamma$ and $2^{\ast}_{N,a,b} > 2$ ensures we can choose $T> 0$ suitably large so that $I_{\alpha}(g(T)) < 0$. Thus, there exists $t = t(\epsilon) \in (0, T)$, depending on $\epsilon$, such that 
$$ I_{\alpha}(g(t ) ) = \max_{0\leq \tau \leq T} I_{\alpha} (g(\tau) ) ~ \mbox{ and so } ~ c \leq I_{\alpha}(t v_{\epsilon}) < \infty.$$
In fact, $t(\epsilon) \in (T_1, T)$ for some $T_1 >0$ independent of $\epsilon$ due to the mountain-pass structure of $I_{\alpha}$.

Our goal is to eventually show that for all sufficiently small $\epsilon > 0$, we have $I(t v_{\epsilon}) <  \frac{2+b-a}{2(N+b)}\mathcal{S}^{\frac{N+b}{2+b-a}}$ thereby deducing the claim \eqref{subenergy level}.

To this end, notice at $\tau$, we have $\frac{d}{d\tau} I_{\alpha}( g(\tau) ) \Big |_{\tau = t } = 0$, i.e., 
$$ 0 = \int_{B} |\nabla v_{\epsilon}|^2 |x|^a \,dx - \int_{B} v_{\epsilon}^{2^{\ast}_{N,a,b} + q(r) } t^{2^{\ast}_{N,a,b} - 2 + q(r) } |x|^b \,dx.$$
We shall use this identity to first estimate $t = t(\epsilon)$. Namely, we claim 
\begin{lemma}\label{beta term}
For all suitably small $\epsilon > 0$, there holds
$$ t(\epsilon) = 1 + \beta(\epsilon) := 1 + O(\epsilon^{\alpha\theta} |\log \epsilon|^{1+\beta}) .$$
\end{lemma}
\begin{proof}
Applying the asymptotic properties of Lemma \ref{asymptotic} to the last identity leads us to 
\begin{align}\label{initial asymptotic}
0 = {} &  \int_{B} |\nabla v_{\epsilon}|^2 |x|^a \,dx - t^{2^{\ast}_{N,a,b} - 2}\Big[ \int_{B}v_{\epsilon}^{2^{\ast}_{N,a,b} } |x|^b \,dx + \int_{B} v_{\epsilon}^{2^{\ast}_{N,a,b}} \Big( (t v_{\epsilon})^{q(r)} - 1 \Big) |x|^b \,dx \Big] \notag \\
= {} & \mathcal{S}^{\frac{N+b}{2+b-a}} + O(\epsilon^{ \frac{2(N-2+a)}{2+b-a} }) -   t^{2^{\ast}_{N,a,b} - 2} \Big[\mathcal{S}^{\frac{N+b}{2+b-a}} - O(\epsilon^{ \frac{2(N+b)}{2+b-a}  } ) \Big] \notag\\
{} & ~\,~ \, ~\, ~\,~ \, ~\, -  t^{2^{\ast}_{N,a,b} - 2} \int_{B} v_{\epsilon}^{2^{\ast}_{N,a,b}} \Big( (t v_{\epsilon})^{q(r) } - 1 \Big) |x|^b \,dx \notag\\
= {} &  \mathcal{S}^{\frac{N+b}{2+b-a}} (1 - t^{2^{\ast}_{N,a,b} - 2}) + O(\epsilon^{ \frac{2(N-2+a)}{2+b-a} }) + t^{2^{\ast}_{N,a,b} - 2} O(\epsilon^{ \frac{2(N+b)}{2+b-a} }) \notag \\
{} &  ~\,~ \, ~\, ~\,~ \, ~\, -  t^{2^{\ast}_{N,a,b} - 2} \int_{B} v_{\epsilon}^{2^{\ast}_{N,a,b}} \Big( (t v_{\epsilon})^{q(r)} - 1 \Big) |x|^b \,dx.
\end{align}
Now, we estimate the last term and assert
\begin{equation}\label{asymptotic claim}
I:= \int_{B} v_{\epsilon}^{2^{\ast}_{N,a,b}} ( (t v_{\epsilon})^{q(r)} - 1) |x|^b \,dx = O(\epsilon^{\alpha\theta} |\log \epsilon|^{1+\beta}) + O(\epsilon^{\frac{N+b}{2+b-a}}).
\end{equation}

To this end, take $R_{\epsilon} = \epsilon^{\frac{1}{2+b-a}} \Big( \sqrt{(N+b)(N-2+a)} t^{\frac{2+b-a}{N-2+a}} - \epsilon \Big)^{\frac{1}{2+b-a}}$ so that $tv_{\epsilon}(r) \geq 1$ if and only if $ 0\leq r \leq R_{\epsilon}$. Recalling $0 < T_1 \leq t \leq T$ with $T$ and $T_1$ being independent of $\epsilon$, we get that $R_\epsilon = O(\epsilon^{\theta/2})$. Hence, for all suitably small $\epsilon> 0$,  $\epsilon^{ \frac{2}{2+b-a} } < R_{\epsilon}$ and
\begin{align*}
 \frac{1}{\omega_N} \int_{B}  {} & v_{\epsilon}^{2^{\ast}_{N,a,b}} \Big( (t v_{\epsilon})^{q(r)} - 1 \Big) |x|^b \,dx \\
 = {} & \int_{0}^{1} v_{\epsilon}(r)^{2^{\ast}_{N,a,b}} \Big( (t v_{\epsilon}(r))^{q(r)} - 1 \Big) r^{N-1+b} \,dr \\
= {} & \int_{0}^{1} v_{\epsilon}(r)^{2^{\ast}_{N,a,b}} \Big( e^{q(r) \log t v_{\epsilon}(r)} - 1 \Big) r^{N-1+b} \,dr \\
\leq {} & \int_{0}^{R_{\epsilon} } v_{\epsilon}(r)^{2^{\ast}_{N,a,b}} \Big( e^{q(r) \log t v_{\epsilon}(r)} - 1 \Big) r^{N-1+b} \,dr \\
\leq {} & \Big(  \int_{0}^{\epsilon^{\theta}} +  \int_{\epsilon^{\theta}}^{R_{\epsilon} } \Big) v_{\epsilon}(r)^{2^{\ast}_{N,a,b}} \Big( e^{q(r) \log t v_{\epsilon}(r)} - 1 \Big) r^{N-1+b} \,dr =: II + III.
\end{align*}
By the monotonicity of $q(r)$ and because $q(r) \leq Cr^{\alpha}|\log r|^{\beta}$ for small $r>0$, 
\begin{equation*}
II \leq C\int_{0}^{\epsilon^{\theta} } v_{\epsilon}(r)^{2^{\ast}_{N,a,b}} q(r) \log (1/\epsilon) r^{N-1+b} \,dr \leq C\epsilon^{\alpha\theta } |\log \epsilon|^{1+\beta} \int_{0}^{\epsilon^{\theta}}  v_{\epsilon}(r)^{2^{\ast}_{N,a,b}} r^{N-1+b} \,dr 
\end{equation*}
and
\begin{align*}
III &\leq C\int_{\epsilon^\theta}^{R_\epsilon}
(\epsilon^{\frac{2(N+b)}{2+b-a}}r^{-2(N+b)})
q(r)\log(1/\epsilon)r^{N-1+b}\,dr\\
&\leq C\epsilon^{(N+b)\theta}|\log\epsilon|
\int_{\epsilon^\theta}^{R_\epsilon}
q(r)r^{-(N+b)}\frac{dr}{r}\\
&\leq C\epsilon^{(N+b)\theta}|\log\epsilon|^{1+\beta}
\int_{\epsilon^\theta}^{R_\epsilon}
r^{\alpha-(N+b)}\frac{dr}{r}\\
&\leq C\epsilon^{\alpha\theta}|\log\epsilon|^{1+\beta}.
\end{align*}
Moreover, 
\begin{align*}
I \geq - C\int_{R_{\epsilon}}^{1} ( \epsilon^{\frac{2(N+b)}{2+b-a}}r^{-2(N+b)}) r^{N-1+b} \,dr = -C\epsilon^{\frac{2(N+b)}{2+b-a}}\int_{R_{\epsilon}}^{1} r^{-(N+b)} \,\frac{dr}{r} \geq -C\epsilon^{\frac{N+b}{2+b-a}}
\end{align*}
Combining this with the estimates for $II$ and $III$ will lead to assertion \eqref{asymptotic claim}. Therefore, it follows from \eqref{initial asymptotic} that
\begin{equation}\label{asymptotic t epsilon}
0 = \mathcal{S}^{\frac{N+b}{2+b-a}} (1-t^{2^{\ast}_{N,a,b}-2}) + O(\epsilon^{(N-2+a)\theta }) + t^{2^{\ast}_{N,a,b}-2}[ O(\epsilon^{ \alpha\theta} ) |\log \epsilon|^{1+\beta} + O(\epsilon^{\frac{N+b}{2+b-a}})] ,
\end{equation}
thereby revealing $t = t(\epsilon) \longrightarrow 1$ as $\epsilon \longrightarrow 0$. Thus, an expansion yields $t^{2^{\ast}_{N,a,b} - 2} = 1 + (2^{\ast}_{N,a,b} - 2)\xi^{2^{\ast}_{N,a,b}-3} (t - 1)$ for some $\xi$ between $t$ and $1$. Inserting this into \eqref{asymptotic t epsilon} and noting \eqref{alpha}, we establish our last claim that $t - 1 = O(\epsilon^{ (N-2+a)\theta}) + O(\epsilon^{\frac{N+b}{2+b-a}}) + O(\epsilon^{\alpha\theta}) |\log \epsilon|^{1+\beta} = \beta(\epsilon)$.
\end{proof}

With our asymptotic estimate of $t(\epsilon)$ for $\epsilon$ near $0$, we are ready to prove Proposition \ref{subenergy level prop}.
\begin{proof}[Proof of Proposition \ref{subenergy level prop}]
We estimate $I_{\alpha}(tv_{\epsilon})$ by applying Lemma \ref{asymptotic} and Lemma \ref{beta term} to get
\begin{align*}
I_{\alpha}(tv_{\epsilon}) = {} & \frac{1}{2} \int_{B} t^2 |\nabla v_{\epsilon} |^2 |x|^a \,dx - \int_{B} \frac{t^{2^{\ast}_{N,a,b} + q(r) } }{2^{\ast}_{N,a,b} + q(r)} v_{\epsilon}^{2^{\ast}_{N,a,b}+q(r) } |x|^b \,dx \\
= {} & \frac{1}{2}(1 + \beta(\epsilon))^2 (\mathcal{S}^{\frac{N+b}{2+b-a}} + O( \epsilon^{\frac{2(N-2+a)}{2+b-a}}) ) - \int_{B} \frac{(1+\beta(\epsilon) )^{p(r) } }{p(r)} v_{\epsilon}^{p(r) } |x|^b \,dx \\
= {} & \frac{1}{2}\mathcal{S}^{\frac{N+b}{2+b-a}}  + \beta(\epsilon)\mathcal{S}^{\frac{N+b}{2+b-a}} + O(\beta(\epsilon)^2) + O( \epsilon^{\frac{2(N-2+a)}{2+b-a}}) \\
{} & ~\,~\,~\, - \int_{B} \frac{ 1 + (2^{\ast}_{N,a,b} + q(r))\beta(\epsilon) + O(\beta(\epsilon)^2) }{2^{\ast}_{N,a,b} + q(r)} v_{\epsilon}^{2^{\ast}_{N,a,b} } |x|^b \,dx \\
{} & ~\,~\,~\,~\,~\,~\,~\,~\,- \int_{B} \frac{(1+\beta(\epsilon) )^{2^{\ast}_{N,a,b} + q(r) } }{2^{\ast}_{N,a,b} + q(r)} ( v_{\epsilon}^{2^{\ast}_{N,a,b}+q(r) } -  v_{\epsilon}^{2^{\ast}_{N,a,b} }) |x|^b \,dx\\
\leq {} &  \frac{1}{2}\mathcal{S}^{\frac{N+b}{2+b-a}}  + \beta(\epsilon)\mathcal{S}^{\frac{N+b}{2+b-a}} + O(\beta(\epsilon)^2) \\
{} & ~\,~\,~\, + O( \epsilon^{\frac{2(N-2+a)}{2+b-a}}) - \beta(\epsilon)(\mathcal{S}^{\frac{N+b}{2+b-a}} + O(\epsilon^{\frac{2(N+b)}{2+b-a} }) ) \\
{} &  ~\,~\,~\,~\, -(1+ O(\beta(\epsilon)^2 ))\int_{B} \frac{1}{p(r)} v_{\epsilon}^{2^{\ast}_{N,a,b}} |x|^b \,dx - c\int_{B} (v_{\epsilon}^{2^{\ast}_{N,a,b}+q(r)} - v_{\epsilon}^{2^{\ast}_{N,a,b}}) |x|^b \,dx \\
\leq {} & \frac{1}{2}\mathcal{S}^{\frac{N+b}{2+b-a}} + O(\beta(\epsilon)^2) + O( \epsilon^{\frac{2(N-2+a)}{2+b-a}}) + O(\beta(\epsilon)\epsilon^{\frac{2(N+b)}{2+b-a} }) - \frac{1}{2^{\ast}_{N,a,b}}\mathcal{S}^{\frac{N+b}{2+b-a}} \\
{} & + \int_{B} (\frac{1}{2^{\ast}_{N,a,b}} - \frac{1}{2^{\ast}_{N,a,b} + q(r)} ) v_{\epsilon}^{2^{\ast}_{N,a,b}} |x|^b \,dx  - c\int_{B} (v_{\epsilon}^{2^{\ast}_{N,a,b}+q(r)} - v_{\epsilon}^{2^{\ast}_{N,a,b}}) |x|^b \,dx.
\end{align*}
Using parts (3) and (4) of Lemma \ref{asymptotic}  to estimate the last two integral terms above, and in view of \eqref{alpha}, owing to asymptotics leads us to
\begin{align*}
I_{\alpha}(tv_{\epsilon}) \leq {} & \frac{2+b-a}{2(N+b)}\mathcal{S}^{\frac{N+b}{2+b-a}} + O(\beta(\epsilon)^2) + O( \epsilon^{(N-2+a)\theta}) + O(\beta(\epsilon)\epsilon^{(N+b)\theta }) \\
{} &  ~\,~\, + O(\epsilon^{\alpha\theta}|\log \epsilon|^{\beta})- c \epsilon^{\alpha\theta}|\log \epsilon|^{1+\beta} \\
< {} & \frac{2+b-a}{2(N+b)}\mathcal{S}^{\frac{N+b}{2+b-a}},
\end{align*}
provided we choose $\epsilon$ small enough. This completes the proof of the proposition.
\end{proof}

The next result shows the functional $I_{\alpha}$ satisfies the $(PS)_c$ condition so long as \eqref{subenergy level} holds.
\begin{lemma}\label{relative compactness}
Let $c$ be defined by \eqref{c}. Then, every $(PS)_c$ sequence $\{u_n\}$ of $I_{\alpha}$, i.e., 
$$ I_{\alpha}(u_n) \longrightarrow c ~ \mbox{ and } ~ I_{\alpha}'(u_n) \longrightarrow 0,$$
is precompact in $H_{0,rad}^{1,a}(B)$.
\end{lemma}

\begin{proof}
From the assumptions, we can easily show a $(PS)_c$ sequence $\{ u_n\}$ is bounded in $H_{0,rad}^{1,a}(B)$, and therefore, up to subsequences, $u_n \rightharpoonup u$ for some $u \in H_{0,rad}^{1,a}(B)$ and $u_n \longrightarrow u$ almost everywhere. Then, by Theorem \ref{theorem1} and standard weak convergence arguments, $\int_{B} |u_{n}|^{2^{\ast}_{N,a,b} + q(r)-2}u_n \phi |x|^b \,dx \longrightarrow \int_{B} |u|^{2^{\ast}_{N,a,b} + q(r)-2}u\phi |x|^b \,dx$. Hence, for each $\phi \in H_{0,rad}^{1,a}(B)$, we have $\langle I_{\alpha}'(u_n), \phi \rangle \longrightarrow \langle I_{\alpha}'(u), \phi \rangle = 0$, i.e., 
$$ \frac{\partial}{\partial t}I_{\alpha}(u+t\phi)\Big |_{t = 0} = \int_{B} \nabla u \cdot \nabla \phi |x|^a \,dx - \int_{B} |u|^{2^{\ast}_{N,a,b}-2 + q(r)}u \phi |x|^b \,dx = \langle \phi, I_{\alpha}'(u)\rangle = 0.$$
Namely, $u$ satisfies problem \eqref{bvp} weakly. If we take $\phi = u$ in the previous identity, we get 
$$ \int_{B} |\nabla u|^2 |x|^a \,dx = \int_{B} |u|^{2^{\ast}_{N,a,b} + q(r)} |x|^b \,dx$$
and thus
\begin{equation}\label{II1}
I_{\alpha}(u) = \int_{B} \Big( \frac{1}{2} - \frac{1}{2^{\ast}_{N,a,b} + q(r) }\Big) |u|^{2^{\ast}_{N,a,b} + q(r)} |x|^b \,dx \geq 0.
\end{equation}
According to Lemma \ref{BL}, we have 
\begin{equation*}
I_{\alpha}(u_n) = I_{\alpha}(u) + I_{\alpha}(u_n - u) + o(1).
\end{equation*}
Hence, combining this with \eqref{II1} and Proposition \ref{subenergy level prop} leads us to
\begin{equation}\label{II2}
I_{\alpha}(u_n - u) = I_{\alpha}(u_n) - I_{\alpha}(u) + o(1) \leq I_{\alpha}(u_n) + o(1) \leq c + o(1) < \frac{2+b-a}{2(N+b)}\mathcal{S}^{\frac{N+b}{2+b-a}}.
\end{equation}
Moreover, applying Lemma \ref{BL} once again will show
\begin{align*}
\int_{B} {} & |\nabla( u_n - u)|^2 |x|^a \,dx - \int_{B} |u_n - u|^{2^{\ast}_{N,a,b} + q(r)} |x|^b \,dx = \langle I_{\alpha}'(u_n - u), u_n - u \rangle \\
= {} & \langle I_{\alpha}'(u_n), u_n - u \rangle + o(1) = o(1).
\end{align*}
That is, $\|u_n - u\|_{H^{1,a}_{0}(B)}^2 = \int_{B} |u_n - u|^{2^{\ast}_{N,a,b} + q(r)} |x|^b \,dx + o(1)$ and 
\begin{align*}
I_{\alpha}(u_n - u) = {} & \int_{B} \Big( \frac{1}{2} - \frac{1}{2^{\ast}_{N,a,b} + q(r)} \Big) |u_n - u|^{2^{\ast}_{N,a,b} + q(r)} |x|^b \,dx +o(1)\\
\geq {} &  \int_{B} \Big( \frac{1}{2} - \frac{1}{2^{\ast}_{N,a,b}} \Big) |u_n - u|^{2^{\ast}_{N,a,b} + q(r)} |x|^b \,dx +o(1) \\
\geq {} & \frac{2+b-a}{2(N+b)} \int_{B} |u_n - u|^{2^{\ast}_{N,a,b} + q(r)} |x|^b \,dx + o(1) \\
= {} &  \frac{2+b-a}{2(N+b)}  \|u_n - u\|_{H^{1,a}_{0}(B)}^2 + o(1).
\end{align*}
In other words, $\|u_n - u\|_{H^{1,a}_{0}(B)}^2 \leq \frac{2(N+b)}{2+b-a} I_{\alpha}(u_n-u) + o(1)$, and so \eqref{II2} yields $\|u_n - u\|_{H^{1,a}_{0}}^2 < \mathcal{S}^{\frac{N+b}{2+b-a}} = \mathcal{S}^{\frac{2^{\ast}_{N,a,b}}{2^{\ast}_{N,a,b} -2}}$. Therefore, we can choose a small enough $\delta > 0$ such that $\delta \mathcal{S}^{\frac{2^{\ast}_{N,a,b}}{2}} \leq \mathcal{S}^{\frac{2^{\ast}_{N,a,b}}{2}} - \|u_n - u\|_{H^{1,a}_{0}(B)}^{2^{\ast}_{N,a,b}-2}$, then
$$\delta \leq 1 - \mathcal{S}^{-\frac{2^{\ast}_{N,a,b} }{2} }\|u_n - u\|_{H^{1,a}_{0}(B)}^{2^{\ast}_{N,a,b}-2}.$$ 
From the Hardy-Sobolev inequality, 
$$ \mathcal{S} \|u_n - u\|_{L_{b}^{2^{\ast}_{N,a,b} } (B) }^{2} \leq  \|u_n - u\|_{H^{1,a}_{0}(B)}^2.$$
Then we arrive at
\begin{align*}
\delta  \|u_n - u\|_{H^{1,a}_{0}(B)}^2 \leq {} & \|u_n - u\|_{H^{1,a}_{0}(B)}^2(1 - \mathcal{S}^{-\frac{2^{\ast}_{N,a,b}}{2} }\|u_n - u\|_{H^{1,a}_{0}(B)}^{2^{\ast}_{N,a,b}-2} ) \\
= {} &  \|u_n - u\|_{H^{1,a}_{0}(B)}^2 - \mathcal{S}^{-\frac{2^{\ast}_{N,a,b}}{2} }\|u_n - u\|_{H^{1,a}_{0}(B)}^{2^{\ast}_{N,a,b}}\\
\leq {} &  \|u_n - u\|_{H^{1,a}_{0}(B)}^2 -  \int_{B} |u_n - u|^{2^{\ast}_{N,a,b} } |x|^b \,dx\\
\leq {} &  \|u_n - u\|_{H^{1,a}_{0}(B)}^2 -  \int_{B} |u_n - u|^{2^{\ast}_{N,a,b} + q(r)} |x|^b \,dx + o(1)\\
= {} & o(1).
\end{align*}
This proves that $\{u_n\}$ converges strongly to $u$ in $H^{1,a}_{0}(B)$.
\end{proof}

We are now prepared to prove Theorem \ref{theorem3}.

\begin{proof}[Proof of Theorem \ref{theorem3}]
By definition of $c$ in \eqref{c}, we can extract a $(PS)_c$ sequence $\{u_n\} \subset H^{1,a}_{0,rad}(B)$ of $I_{\alpha}$, which converges strongly to some $u \in H^{1,a}_{0,rad}(B)$ thanks to Lemma \ref{relative compactness}. If $u \not \equiv 0$, then this $u$ is a non-negative, non-trivial solution of problem \eqref{bvp} and we are done. Otherwise, if $u = 0$, then we shall show that the sequence $\{u_n\}$ is also a $(PS)_c$ sequence for the functional $I_{0}$ related to the classical Hardy-Sobolev inequality, where 
$$ I_{0}(u) = \frac{1}{2} \int_{B} | \nabla u|^2 \, |x|^a dx - \frac{1}{2^{\ast}_{N,a,b} }\int_{B} u^{2^{\ast}_{N,a,b} } |x|^b \,dx.$$
Given $\epsilon > 0$, and choosing $\rho$ sufficiently small, similar arguments to those in the proof of Lemma \ref{BS lemma} reveal  
\begin{align*}
\int_{0}^{1} |u_{n}(r)|^{2^{\ast}_{N,a,b} } {} &  \Big( |u_{n}(r)|^{q(r) } - 1 \Big) r^{N-1+b} \,dr \\
= {} & \Big(\int_{0}^{\rho} + \int_{\rho}^{1} \Big)  |u_{n}(r)|^{2^{\ast}_{N,a,b} } \Big( |u_{n}(r)|^{q(r) } - 1 \Big) r^{N-1+b} \,dr \\
\leq {} & Cq(\rho) \log(1/\rho) +  \int_{\rho}^{1}  |u_{n}(r)|^{2^{\ast}_{N,a,b} } \Big( |u_{n}(r)|^{q(r) } - 1 \Big) r^{N-1+b} \,dr \\
\leq {} & \epsilon. 
\end{align*}
Thus,
\begin{align*}
 \int_{0}^{1} |u_{n}(r)|^{2^{\ast}_{N,a,b} + q(r) } {} & r^{N-1+b} \,dr = \int_{0}^{1} |u_{n}(r)|^{2^{\ast}_{N,a,b} } r^{N-1+b} \,dr \\
{} & ~\,~\,~\,~\,~\,~\, + \int_{0}^{1} |u_{n}(r)|^{2^{\ast}_{N,a,b} } \Big( |u_{n}(r)|^{q(r) } - 1 \Big) r^{N-1+b} \,dr \\
= {} & \int_{0}^{1} |u_{n}(r)|^{2^{\ast}_{N,a,b} } r^{N-1+b} \,dr + o(1)
\end{align*}
and we deduce that $I_{\alpha}(u_n) = I_{0}(u_n) + o(1)$. Similarly, we show
\begin{align*}
 \int_{0}^{1} |u_{n}(r)|^{2^{\ast}_{N,a,b} -1 +q(r) } {} & v(r) r^{N-1+b} \,dr \\
 = {} & \int_{0}^{\rho} |u_{n}(r)|^{2^{\ast}_{N,a,b} -1 +q(r) }v(r) r^{N-1+b} \,dr \\
{} & ~\,~\,~\,~\,~\,~\, +  \int_{\rho}^{1} |u_{n}(r)|^{2^{\ast}_{N,a,b} -1 } \Big( |u_{n}(r)|^{q(r) }- 1 \Big) v(r) r^{N-1+b} \,dr + o(1)\\
= {} &  \int_{0}^{\rho} |u_{n}(r)|^{2^{\ast}_{N,a,b} -1 +q(r) }v(r) r^{N-1+b} \,dr + o(1),
 \end{align*}
 which will imply $I_{\alpha}'(u_n) = I_{0}'(u_n) + o(1)$. 
 Hence, the sequence $\{ u_n \}$ is also a $(PS)_c$ sequence for the functional $I_{0}$; however, as $\{u_n\}$ converges strongly to $u = 0$, this contradicts the positivity of the energy, i.e., $I_{0}(u_n) \longrightarrow c > 0$.
 \end{proof}

We now prove Theorem \ref{theorem4}. We do so by considering the initial value problem,
\begin{equation}\label{IVP}
\left\{ \begin{array}{cc}
 r^a (u''(r) + ( \frac{N-1 + a}{r} ) u'(r)) + r^{b}u(r)^{p-1+q(r)} = 0, ~ u(r) > 0, ~ 0 < r < R_0, \medskip \\
   u'(r) = o(r^{-(N-1+a)}) ~ \mbox{ near } ~ r = 0, ~ u(0) = u_0,
\end{array}\right.
\end{equation}
where $u_0$ is any fixed initial condition. 

\begin{proof}[Proof of Theorem \ref{theorem4}]
Notice the equation in \eqref{IVP} can be rewritten into the form
$$ -(r^{N-1+a}u'(r) )' = r^{N-1+b}u(r)^{p-1+q(r) },$$
thus integrating this will give us that for $0 < r < R$, $u'(r) < 0$ due to the positivity of solutions and that $u(r) = Tu(r)$, where
$$Tu(r):= u_0 - \int_{0}^{r} \int_{0}^{t} \frac{s^{N-1+b}}{t^{N-1+a}}u(s)^{p-1+q(s)} \,ds\,dt.$$
For each fixed $u_0 > 0$, the local existence and uniqueness of a solution $u(\cdot, u_0) \in C^{2}((0,R_0))\cap C([0,R_0])$ to \eqref{IVP} follows from a standard fixed point argument applied to the map $T$ on an appropriate subspace of continuous functions. Furthermore, we can assume $[0,R_0]$ is the maximal interval of existence of the solution $u(\cdot, u_0)$. Specifically, for any given $0 < u_0 \leq 1$, we claim that the corresponding solution must be global, i.e, $R_0 = +\infty$. If not and $R_0 < +\infty$, then the monotonicity property $u'(r,u_0)< 0$ for $r > 0$ implies $0 \leq u(r, u_0) \leq 1$ in $[0,R_0)$ and $u(R_0,u_0) = 0$. That is, $u(x):= u(|x|,u_0) \in C^{2}(B_{R_0}\backslash\{0\})\cap C(\overline{B_{R_0}})$ is a non-trivial, radially symmetric solution of \eqref{bvp} in $\Omega = B_{R_0}$ with $0\leq u \leq 1$, which contradicts Theorem \ref{nonexistence theorem}. Hence, $R_0 = +\infty$ thereby obtaining the desired solution.

\end{proof}

\noindent{\bf{Acknowledgements}}:
A portion of this work was done during the author's visit to the School of Mathematical and Statistical Sciences at Shanghai Jiao Tong University in the summer and winter months of 2024. The author would like to sincerely thank the school at Shanghai Jiao Tong University for their support during his visit. 

\bibliographystyle{alpha}

\bibliography{refs.bib}

\end{document}